\documentclass[12pt,letterpaper]{article}

\usepackage[margin=1in]{geometry}
\usepackage{setspace}
\usepackage{amsmath,amssymb}
\usepackage{amsthm} 
\usepackage{lmodern}
\usepackage{iftex}
\usepackage{indentfirst}
\usepackage{setspace}
\usepackage{enumitem} 
\usepackage{graphicx}
\usepackage{listings}
\usepackage{float} 
\usepackage{subfig}
\usepackage{algorithm,algorithmic}
\usepackage{bm}
\usepackage{color}
\usepackage{xcolor}
\usepackage{multirow}
\usepackage{makecell}
\usepackage{booktabs}
\usepackage{boxedminipage}  
\usepackage{natbib}
\setcitestyle{authoryear,round}
\usepackage[colorlinks=true,linkcolor=red,citecolor=blue,urlcolor=black]{hyperref}
\usepackage[title]{appendix}
\newtheorem{theorem}{Theorem}
\newtheorem{corollary}{Corollary}
\newtheorem{lemma}{Lemma}
\newtheorem{definition}{Definition}
\newtheorem{assumption}{Assumption}
\newtheorem{remark}{Remark}

\usepackage{array}

\title{\vspace{-1.5cm}Policy Optimization in Finite-Horizon Markov Decision Processes }
\author{Junkai Hu\thanks{J. Hu is with the School of Mechanical and Electrical Engineering, Shenzhen Polytechnic University, Shenzhen
518055, China. (email: hujk91@szpu.edu.cn)}
, \quad Zhihui Yu\thanks{Z. Yu is with the Laboratory for AI-Powered Financial Technologies Ltd., Hong Kong SAR, China.}
, \quad Li Xia\thanks{L. Xia is with the School of Business, Sun Yat-Sen University, Guangzhou 510275, China.}
}
\date{}

\begin{document}

\maketitle
\vspace{-0.2cm}
\begin{abstract}
    Finite-horizon Markov decision processes (MDPs) are traditionally solved via value-based backward dynamic programming (DP). In contrast, the theoretical development of corresponding policy-based methods has received relatively limited attention, partly because of nonconvex objectives and strong coupling across decision stages. This paper analyzes policy iteration (PI) and projected policy gradient (PPG) for finite-horizon tabular MDPs. For PI, the policy improvement is conducted across all decision stages simultaneously in parallel, while the policy evaluation retains the backward induction procedure. We prove that the number of PI improvement sweeps required to reach optimality is bounded by the planning horizon and identify conditions under which its ideal stage-parallel running-time bound is smaller than that of standard DP. 
For PPG, under a uniform state coverage condition, we establish the global optimality of first-order stationary points using performance difference and PG formulas. With exact gradients, we further prove that PPG converges monotonically to the global optimum at a non-asymptotic linear rate for any positive constant step size and derive a finite-iteration bound based on a one-step optimality condition. We also clarify the relationship between PPG and PI and derive an additional, gap-dependent iteration bound for PI. Numerical experiments on inventory models illustrate the convergence behavior and computational performance of both methods.
    
\end{abstract}


\section{Introduction}
 
Reinforcement learning (RL) has achieved remarkable success in real-world applications, including the game of Go \citep{silver2016mastering} and large language models \citep{guo2025deepseek}. Among various RL methods, policy-based methods, especially policy gradient (PG) algorithms, are particularly popular due to their model-free nature and high flexibility.
Numerous variants of PG methods have been proposed, including the well-known natural PG \citep{kakade2001natural}, trust region policy optimization \citep{schulman2015trust}, and proximal policy optimization \citep{schulman2017proximal}. Although practical RL often uses neural network policies, studying PG methods with fully expressive policy classes separates the intrinsic challenges of policy optimization in Markov decision processes (MDPs) from those arising from function approximation, thereby providing fundamental insights into the convergence of RL algorithms.   

Recently, substantial progress has been made in understanding the global optimality and convergence of PG methods for MDPs despite the nonconvexity of the performance function \citep{bhandari2024global,agarwal2021theory}. Nevertheless, most existing studies focus on infinite-horizon settings. In contrast, many real-world applications are intrinsically finite-horizon, including inventory management \citep{chen2004coordinating}, energy scheduling \citep{powell2015tutorial}, and portfolio optimization \citep{li2000optimal}. Although value-based backward dynamic programming (DP) is the classical approach to finite-horizon MDPs, policy-based methods have received far less attention. A key difficulty is the strong coupling across decision stages induced by backward recursions, which makes the analysis of direct policy optimization significantly more challenging. Throughout the remainder of this paper, DP refers to backward induction unless otherwise specified.
 
Several recent works have investigated PG methods in finite-horizon MDPs. The global optimality of first-order stationary points is typically investigated through gradient domination inequalities, such as the Polyak–{\L}ojasiewicz (PL) condition \citep{polyak1963gradient}, and convergence is analyzed using tools from nonconvex optimization \citep{kleinbeyond,chen2024landscape}. These analyses closely follow the framework developed for infinite-horizon MDPs \citep{agarwal2021theory,bhandari2024global,mei2020global,xiao2022convergence}. While successful, their smoothness-based convergence guarantees usually require sufficiently small step sizes, which is misaligned with the step-size regimes commonly adopted in practice.

The theoretical understanding of policy iteration (PI) for finite-horizon MDPs is even more limited. In discounted infinite-horizon MDPs, \citet{bhandari2021linear} show that several PG algorithms, including projected policy gradient (PPG) and natural PG, converge to PI as the step size approaches infinity. This equivalence indicates geometric convergence at the discounted rate $\gamma$, aligning with the convergence rate of standard PI. However, this argument relies crucially on the $\gamma$-contraction property of the Bellman operator. In finite-horizon MDPs, such a contraction property is absent \citep{puterman2014markov}, and standard contraction-based analyses cannot be directly applied. As a result, explicit convergence rate guarantees for finite-horizon PI, as well as the convergence behavior of finite-horizon PG methods under arbitrary constant step sizes, have not been fully investigated.

\subsection{Our Contributions}
Motivated by these gaps, this paper develops and analyzes policy-based optimization methods for finite-horizon MDPs, including PI and PPG methods, and establishes new theoretical guarantees for their convergence and global optimality.  Our main contributions are summarized as follows.
\begin{itemize}
    \item \textbf{Simultaneous PI method and its convergence analysis.}
We study a PI method that performs policy improvement simultaneously across all decision stages while retaining the backward recursive structure of policy evaluation. We prove that PI converges to an optimal policy in at most $T$ iterations. Moreover, we derive conditions under which, with at least $T$ parallel processors, the stage-parallel complexity of PI is asymptotically lower than that of standard backward DP, demonstrating its scalability for problems with large action spaces and long planning horizons. 


\item\textbf{Monotonic global linear convergence of PPG under arbitrary constant step sizes.}
We first prove that every first-order stationary point satisfying the state-coverage condition is globally optimal under direct policy parameterization. Our analysis builds directly from the performance difference and PG formulas and does not rely on gradient-dominance inequalities or the PL condition. Building on this characterization, we derive a global performance-improvement lower bound for PPG, which yields monotonic performance improvement and global convergence to an optimal policy at a non-asymptotic linear rate for any constant step size. Our result provides a finite-horizon convergence guarantee for simultaneous exact PPG updates without imposing a smoothness-based upper bound on the constant step size. We further establish a finite-iteration bound based on a one-step optimality condition.

\item\textbf{Connections between PPG and PI, and a gap-dependent PI bound.}
We characterize the limit of PPG updates as the step size tends to infinity in finite-horizon MDPs and relate it to greedy policy improvement. We also derive a gap-dependent iteration bound for PI through a direct analysis of its greedy updates. Comparing this bound with the horizon-based guarantee identifies the tighter bound in different regimes.
\end{itemize}

Together, these results establish the convergence properties of PI and simultaneous exact PPG in finite-horizon tabular MDPs and elucidate the relationship between the two methods.

\subsection{Related Literature}
Our work is primarily related to two lines of research: (i) mathematical programming methods for finite-horizon MDPs; and (ii) MDP algorithms through the lens of policy gradient methods.

\subsubsection{Mathematical programming methods for finite-horizon MDPs}

DP via backward induction is the most commonly used approach for solving finite-horizon MDPs. By invoking the principle of optimality, this method decomposes a finite-horizon problem into a sequence of single-stage optimization problems. For a $T$-stage MDP with $M$ states and $N$ actions available at each stage, the backward induction procedure requires $TNM^2$ multiplicative operations to compute an optimal policy \citep{puterman2014markov}. As a result, backward induction is computationally feasible only for problems with low-dimensional state and action spaces and a relatively small number of decision stages. However, as the scale of the model increases, the method rapidly becomes computationally intractable due to the well-known curse of dimensionality \citep{Bertsekas2012DP2,Powell2011ADP}.

An alternative approach is to reformulate MDPs as linear programs and solve them using linear programming (LP) techniques. The majority of existing studies focus on stationary, infinite-horizon MDPs \citep{hordijk1979linear,puterman2014markov}, while relatively few works consider LP-based solution methods for nonstationary, finite-horizon MDPs \citep{bhattacharya2017linear}. The attractiveness of the LP formulation lies in its flexibility: it naturally accommodates additional model constraints and enables systematic sensitivity analysis in sequential decision-making problems. Moreover, duality theory provides a powerful analytical framework for characterizing optimal MDP policies through the optimal solutions of the corresponding dual linear programs \citep{puterman2014markov}.

Nevertheless, the LP approach does not alleviate the curse of dimensionality. As the problem scale increases linearly, the size of the state space—and consequently the number of LP variables and constraints—grows exponentially. To mitigate this challenge, approximate DP methods \citep{schweitzer1985generalized} and approximate linear programming (ALP) techniques \citep{de2003linear} have been proposed. Despite their effectiveness in reducing computational complexity, the performance of ALP-based methods is highly sensitive to the choice of basis functions, which remains a critical and nontrivial modeling issue \citep{bhattacharya2017linear}.

As mentioned above, although DP and LP are applicable to finite-horizon MDPs, their high computational complexity and limited parallelizability restrict their use in large-scale problems. In contrast, policy-based methods are more flexible and scalable, facilitating the development of a variety of RL algorithms.

\subsubsection{MDP algorithms through the lens of policy gradient}
Most relevant studies in this line focus on infinite-horizon MDPs and analyze PG methods through the lens of nonconvex optimization \citep{agarwal2021theory, bhandari2024global, mei2020global, cen2022fast, xiao2022convergence}. A common analytical route is to establish the global optimality of first-order stationary points by leveraging gradient-dominance properties implied by the PL condition. Building on this characterization, the smoothness of the performance function is examined to derive global linear or sublinear convergence rates, depending on the specific policy parameterization.

More recently, several works have extended the study of PG methods to finite-horizon settings. \citet{bhandari2024global} derived global optimality conditions for first-order stationary points in a class of finite-horizon MDPs and established the asymptotic convergence of PG methods, while leaving the identification of gradient-dominance conditions as an open problem. Addressing this gap, \citet{kleinbeyond} proved a weak PL condition for finite-horizon MDPs and obtained sublinear convergence guarantees for PG methods under softmax parameterization. In a different direction, \citet{chen2024landscape} investigated the PPG method for MDPs with general state and action spaces, introducing a set of verifiable assumptions under which the Polyak-Łojasiewicz-Kurdyka condition holds, thereby implying linear convergence. Additionally, PG-based actor–critic algorithms have been proposed in \citet{abdulla2007parametrized} and \citet{guin2023policy}; however, their convergence analyses do not establish global optimality.

Despite these advances, smoothness-based convergence guarantees derived from nonconvex optimization theory—both in infinite- and finite-horizon settings—typically require sufficiently small step sizes to control the approximation error induced by local linearization. This stands in contrast to empirical evidence showing that PG methods often perform well with much larger step sizes. This discrepancy highlights a fundamental gap between theoretical analyses and practical behavior. Note that \cite{kleinbeyond} studied the convergence properties of simultaneous PG methods and the backward induction PG method; however, their results for simultaneous PG are limited to sufficiently small step sizes.

In infinite-horizon discounted MDPs, PG methods are known to be closely related to PI, which enjoys a $\gamma$-linear convergence rate. Several PG algorithms, including PPG and softmax natural PG, reduce to PI as the step size tends to infinity. Moreover, for large, finite step sizes, the updates of some PG methods can be interpreted as soft PI updates, which again imply geometric convergence behavior analogous to that of PI \citep{bhandari2021linear, liu2025convergence, liu2024elementary}. These results highlight the close connections between PI and PG methods and show that certain PG methods can achieve monotonic improvement and geometric convergence despite the nonconvexity of the performance function. Motivated by these observations, we investigate PI and PPG in finite-horizon MDPs, establish linear convergence guarantees for both methods, and clarify the connections between them.

Finally, we note that sample-based stochastic optimization and gradient estimation constitute another major line of research in RL \citep{sutton2018reinforcement, robertsonreinforce2025, bubeck2015convex} and stochastic simulation \citep{mohamed2020monte, glasserman1991gradient, fu2006gradient}. In stochastic PG methods, small step sizes are often necessary to ensure stability due to gradient estimation noise. Moreover, although \citet{robertsonreinforce2025} showed that the classic REINFORCE algorithm converges to optimal policies under arbitrary step sizes in finite-horizon MDPs, their analysis relies on a stage-wise backward induction framework. In contrast, our work focuses exclusively on the convergence behavior of PG updates across all stages under exact gradient evaluation and arbitrary step sizes. Extensions to stochastic-gradient settings are possible via classical stochastic approximation theory \citep{borkar2009stochastic}; such extensions are left for future work.

\subsection{Organization}
The rest of this paper is structured as follows. Section~\ref{sec:problem_formulation} presents the problem formulation and relevant definitions of finite-horizon MDPs. Section~\ref{sec:policy_iteration} introduces the PI method and analyzes its convergence properties. Section~\ref{sec:policy_gradient} proves the convergence of PPG under any fixed step size and derives a gap-dependent iteration bound for PI. Section~\ref{sec:experiments} reports numerical experiments illustrating the theoretical results. Section~\ref{sec:conclusion} concludes.

\section{Problem Formulation}
\label{sec:problem_formulation}
A finite-horizon MDP is defined by a tuple $\mathcal{M}=(\mathcal{T},\mathcal{S},\mathcal{A},(P_t,t\in\mathcal{T}),(r_t,t\in\mathcal{T}),\rho_0)$, where $\mathcal{T}:=\{0,\ldots,T-1\}$ is the set of decision epochs with terminal stage $T<\infty$; $\mathcal{S}=\cup_{t=0}^{T}\mathcal{S}_t$ denotes the finite state space, where $\mathcal{S}_t$ is the finite set of feasible states at stage $t$; $\mathcal{A}=\cup_{s\in\mathcal{S}}\mathcal{A}_{s}$ represents the finite action space, where $\mathcal{A}_{s}$ denotes the feasible action set in state $s$; $P_t$ is the transition function at stage $t$, with $P_t(s'|s,a)$ giving the probability of transitioning to state $s'$ when taking action $a$ in state $s$ at stage $t$; the reward function $r_t$ is bounded and specifies the immediate reward $r_t(s,a)$ for taking action $a$ in state $s$ at stage $t$; and $\rho_0 \in \mathcal{P}(\mathcal{S}_0)$ denotes the initial state distribution, where $\mathcal{P}(\cdot)$ represents the set of all probability distributions over a given set. A Markovian policy is $\pi=(\pi_0,\dots,\pi_{T-1})$, where the decision rule $\pi_t(\cdot|s)$ is a probability distribution over $\mathcal{A}_s$ for each $s \in \mathcal{S}_t$. Let $\Pi$ denote the set of all feasible Markovian policies and $\Pi_t$ the set of feasible decision rules at stage $t$.

The decision process evolves in discrete time. At stage $t$, the decision maker first observes the current state $s_t\in\mathcal{S}_t$ and then selects an action $a_t\in\mathcal{A}_{s_t}$ according to the decision rule $\pi_t$. The decision maker then receives an immediate reward $r_t(s_t,a_t)$, and the system transitions to the next state $s_{t+1}\sim P_t(\cdot\mid s_t,a_t)$. The value function under any policy $\pi\in\Pi$ starting from state $s$ at stage $t$ is
\begin{align*}
    V_t^\pi(s):=\mathbb{E}\left[\sum\limits_{\tau=t}^{T-1} r_\tau(s_\tau,a_\tau)\;\Big|\;s_t=s,\pi \right],
\end{align*}
which describes the expected cumulative reward from stage $t$ to stage $T-1$. The expectation is taken over the Markovian trajectory $(s_t,a_t,\dots,s_{T-1},a_{T-1})$, where $s_t=s$, $a_\tau\sim\pi_\tau(\cdot|s_\tau)$, and $s_{\tau+1}\sim P_\tau(\cdot|s_\tau,a_\tau)$ for $\tau=t,\dots,T-1$. Moreover, we define the stage-wise action-value function and advantage function as follows:
\begin{align*}
    Q_t^{\pi}(s,a) &:=r_t(s,a) + \mathbb{E}\left[ \sum\limits_{\tau=t+1}^{T-1} r_\tau(s_\tau,a_\tau)\;\Big|\;s_t=s,a_t=a,\pi \right], \\
    A_t^{\pi}(s,a) &:= Q_t^{\pi}(s,a) - V_t^{\pi}(s),
\end{align*}
where $Q_t^{\pi}(s,a)$ represents the expected cumulative reward when starting from state $s$, taking action $a$ at stage $t$, and then following decision rules $(\pi_{t+1},\dots,\pi_{T-1})$, and  $A_t^{\pi}$ quantifies the advantage of taking action $a$ in state $s$ relative to the expected cumulative reward under policy $\pi$ from stage $t$.

The objective function under policy $\pi \in \Pi$ and initial state distribution $\rho_0$ is defined as
\begin{align*}
J^\pi:=\mathbb{E}_{s\sim\rho_0}\left[V_0^\pi(s)\right]=\mathbb{E}\left[ \sum\limits_{t=0}^{T-1} r_t\big(s_t,a_t\big)\;\Big|\; s_0\sim \rho_0,\pi \right].
\end{align*}
Let $\rho_t^\pi$ denote the state-visitation distribution at stage $t \in \mathcal T$ under policy $\pi$, where $\rho_0^{\pi}=\rho_0$ and
\begin{equation*}
    \rho_t^{\pi}(s_t)=\sum\limits_{s_{t-1}\in \mathcal{S}_{t-1}}\rho_{t-1}^{\pi}(s_{t-1})\sum\limits_{a\in \mathcal{A}_{s_{t-1}}}\pi_{t-1}(a|s_{t-1})P_{t-1}(s_t|s_{t-1},a),\quad\forall t \ge 1.
\end{equation*} 
Then, the objective function can be reformulated as
\begin{align*}
J^\pi=\sum\limits_{t=0}^{T-1}\mathbb{E}_{s_t\sim \rho_t^{\pi}, \, a_t\sim\pi_t(\cdot|s_t)}\left[r_t(s_t,a_t)\right].
\end{align*}
A policy $\pi^*$ is said to be optimal if it maximizes the objective function $J^\pi$ over the feasible Markovian policy space $\Pi$, and we denote by $J^*$  the optimal objective value.

For a given policy $\pi \in \Pi$ and a value vector $V_{t+1}$ with dimension $|\mathcal{S}_{t+1} |$, we define the policy evaluation operator $\mathbb{L}^{\pi}_t$ by
\begin{equation*}
    \mathbb{L}^{\pi}_t V_{t+1}(s_t):=\mathbb{E}_{a_t\sim\pi_t(\cdot|s_t)}\left[r_t(s_t,a_t)+\sum\limits_{s_{t+1}\in \mathcal{S}_{t+1}} P_t(s_{t+1}|s_t,a_t)V_{t+1}(s_{t+1}) \right], \quad \forall s_t\in\mathcal{S}_t. 
\end{equation*}
Similarly, we also define the Bellman optimality operator $\mathbb{L}^*_t$ by
\begin{equation}
\nonumber
    \mathbb{L}^*_t V_{t+1}(s_t):=\max\limits_{a_t \in \mathcal A_{s_t}}\left[r_t(s_t,a_t)+\sum\limits_{s_{t+1}\in \mathcal{S}_{t+1}} P_t(s_{t+1}|s_t,a_t)V_{t+1}(s_{t+1}) \right], \quad \forall s_t\in\mathcal{S}_t. 
    \label{eq:opt_operator}
\end{equation}
For any policy $\pi \in \Pi$, 
given the boundary condition $V_{T}^\pi(\cdot)=0$, the stage-wise functions $V_t^\pi$, $Q_t^\pi$ and $A_t^\pi$ for all $t \in \mathcal T$ can be computed recursively via backward induction using the operator $\mathbb{L}^{\pi}_t$ and corresponding definitions.

By Bellman's principle of optimality \citep{puterman2014markov,bellman1957dynamic}, the optimal value function satisfies
\begin{equation}
    \nonumber
    V_t^*(s_t)=\mathbb{L}^*_t V_{t+1}^*(s_t), \quad\forall s_t \in \mathcal S_t, t \in \mathcal T,
\end{equation}
with terminal condition $V_T^*(s)=0$ for $s\in \mathcal{S}_T$. An optimal Markovian deterministic policy $\pi^*$ can then be recovered via
\begin{equation}
\nonumber
    \pi_t^*(s_t) \in \mathop{\arg\max}\limits_{a_t \in \mathcal A_{s_t}}\left[r_t(s_t,a_t)+\sum\limits_{s_{t+1}\in \mathcal{S}_{t+1}} P_t(s_{t+1}|s_t,a_t)V^*_{t+1}(s_{t+1}) \right], \quad \forall s_t\in\mathcal{S}_t, t \in \mathcal T.
\end{equation}
This backward DP procedure solves the multistage problem through a sequence of coupled single-stage optimization problems.
However, DP performs policy optimization in a stagewise manner, which may be computationally inefficient. 
In the next section, we introduce a PI method for finite-horizon MDPs that enables simultaneous policy improvement across all stages, and compare its time complexity with that of backward DP.

\section{Policy Iteration in Finite-Horizon MDPs}
\label{sec:policy_iteration}

In this section, we first derive the performance difference formula in Lemma~\ref{lemma:perf_difference}, which quantifies the performance difference between any two policies, and serves as a key result for designing policy optimization approaches. Similar results have been presented in alternative forms by \cite{chen2017sensitivity}, \cite{kleinbeyond} and \cite{chen2024landscape}. The proof is presented in Appendix~\ref{app:proof_difference}.

\begin{lemma}
\label{lemma:perf_difference}
    Given any two policies $\pi'$ and $\pi$, the performance difference between them is represented by 
    \begin{equation}
        J^{\pi'} - J^\pi = \sum_{t=0}^{T-1} \left( \mathbb{E}_{s_t \sim \rho_t^{\pi'},\, a_t \sim \pi_t'(\cdot|s_t)} \left[A_t^{\pi}(s_t,a_t)  \right]\right).
        \label{eq:perf_diff}
    \end{equation}
\end{lemma}

Lemma~\ref{lemma:perf_difference} is analogous to the well-known performance difference lemma in the infinite-horizon setting proposed by \cite{kakade2002approximately} and \cite{cao2007stochastic}. In finite-horizon settings, the performance difference is given by the sum of expected advantages under the stage-wise state-visitation distributions and decision rules across all stages. Since $\rho_t^\pi(s) \ge 0$ and $\mathbb{E}_{a \sim \pi_t(\cdot \mid s)}\left[A_t^\pi(s,a)\right] = 0$ for any policy $\pi$, stage $t$, and state $s$, Lemma~\ref{lemma:perf_difference} suggests an effective way to improve policies. Specifically, if we define a new deterministic policy $\pi'$ by
\begin{equation*}
\pi'_t(s) \in \mathop{\arg\max}\limits_{a \in \mathcal{A}_s} A_t^\pi(s,a),
\qquad \forall t \in \mathcal{T}, s \in \mathcal{S}_t,
\end{equation*}
then it is guaranteed that $J^{\pi'} \ge J^\pi$. Motivated by this observation, we propose a PI method in Algorithm~\ref{alg:policy_iteration} for finite-horizon MDPs. Moreover, we establish the global convergence and an upper bound on the number of iterations in Theorem~\ref{thm:PI_convergence}. The corresponding proof is provided in Appendix~\ref{app:proof_PI_convergence}. Let $\pi^{(k)}$ denote the policy after the $k$-th iteration, and abbreviate any quantity $(\cdot)^{\pi^{(k)}}$ as $(\cdot)^{(k)}$.

\begin{algorithm}[!htbp]
    \caption{Policy iteration for finite-horizon MDPs}
    \setstretch{0.9}
    \begin{algorithmic}[1]
        \STATE \textbf{Initialization:} Randomly choose a deterministic policy $\pi^{(0)}$.
        \FOR{$k=0,1,\dots, T-1$}
            \STATE \textbf{Policy evaluation:} Compute the value function recursively via
        \begin{equation}\nonumber
V_t^{(k)}=\mathbb{L}_t^{\pi^{(k)}}V_{t+1}^{(k)}, \quad t=T-1,...,0,
        \end{equation}
        with boundary condition $V_T^{(k)}(\cdot)=0$. Then compute the corresponding state-action value functions $Q_t^{(k)}$ and advantage functions $A_t^{(k)}$ for all $t \in \mathcal T$ by definition.
        \STATE \textbf{Policy improvement:} The policy is updated by 
                \begin{align}
                    \pi_t^{{(k+1)}}(s)= \mathop{\arg\max}\limits_a A_t^{(k)}(s,a), \quad \forall s \in \mathcal{S}_t, t \in \mathcal T. \label{eq:max}
                \end{align}
                (\small Let $\pi_t^{{(k+1)}}(s)=\pi_t^{(k)}(s)$ when $\pi_t^{(k)}(s) $ can already achieve max in (\ref{eq:max}).)
            \IF{$\pi_t^{(k+1)}=\pi_t^{(k)}$ for all stages $t$}
                \STATE \textbf{break}
            \ENDIF
        \ENDFOR
        
        \STATE Return policy $\pi^{(k+1)}$.
    \end{algorithmic}
    \label{alg:policy_iteration}
\end{algorithm}

\begin{theorem}
\label{thm:PI_convergence}
    The objective values generated by
Algorithm~\ref{alg:policy_iteration} are monotonically
nondecreasing: $J^{(k+1)}\geq J^{(k)}$.
Moreover, the algorithm returns a globally optimal deterministic policy after at most \(T\) policy-improvement sweeps.
\end{theorem}

\begin{remark}\label{rem:PI_efficiency}
    Classical PI for infinite-horizon MDPs admits the classical worst-case bound
$|\mathcal A|^{|\mathcal S|}$ on the number of iterations, which grows exponentially with the size of the state space. In contrast, the proposed PI algorithm for finite-horizon MDPs converges in at most $T$ iterations. Although the computational cost of each iteration depends on the state and action spaces, the iteration count itself is completely independent of $|\mathcal S|$ and $|\mathcal A|$.  This distinction highlights a fundamental structural advantage of finite-horizon MDPs and demonstrates the efficiency of the proposed simultaneous policy improvement scheme.
\end{remark}

Next, we analyze the time complexity of the PI method. For simplicity, we assume that the cardinalities of the state and action spaces are identical across stages and are denoted by $|\mathcal S|$ and $|\mathcal A|$, respectively. In each PI iteration, the policy evaluation computes the value functions recursively over all stages and requires $\mathcal O(T|\mathcal S|^2)$ operations for a deterministic policy. Once the value functions have been computed, the policy-improvement step can be performed independently across stages. At each stage, evaluating all state-action pairs requires $\mathcal O(|\mathcal S|^2|\mathcal A|)$ operations. With at least $T$ parallel processors, all stages can be updated simultaneously, yielding an ideal stage-parallel time complexity of $\mathcal O(|\mathcal S|^2|\mathcal A|)$ for the improvement step. Therefore, over $K$ PI iterations, the ideal stage-parallel running-time bound of Algorithm~\ref{alg:policy_iteration} is
$ \mathcal O\left(K|\mathcal S|^2(T+|\mathcal A|)\right)$. This result is summarized in Theorem~\ref{thm:PI_complexity}.
\begin{theorem}
\label{thm:PI_complexity}
Suppose that the state and action spaces have constant cardinalities across stages. If the policy-improvement step is performed simultaneously across all stages using at least $T$ parallel processors, the ideal stage-parallel running-time bound of Algorithm~\ref{alg:policy_iteration} over $K$ iterations is $
\mathcal O\left(K|\mathcal S|^{2}(T + |\mathcal A|)\right).
$
\end{theorem}

To compare this bound with classical backward DP, recall that backward DP has complexity $\mathcal O(T|\mathcal S|^2|\mathcal A|)$. Hence, the ratio of the ideal stage-parallel PI bound to the backward DP bound is
$\frac{K|\mathcal S|^2(T+|\mathcal A|)}
     {T|\mathcal S|^2|\mathcal A|}=
K\left(\frac{1}{T}+\frac{1}{|\mathcal A|}\right).
$
Consequently, PI has a smaller ideal stage-parallel bound whenever
$
K < \frac{T|\mathcal A|}{T+|\mathcal A|}.
$
In particular, when $|\mathcal A|\ge T$, we have $T+|\mathcal A|=\Theta(|\mathcal A|)$. Together with the
finite-iteration guarantee $K\le T$, this yields
$
K|\mathcal S|^2(T+|\mathcal A|)
=
\mathcal O(T|\mathcal S|^2|\mathcal A|).
$
Thus, ideal stage-parallel PI is no worse in asymptotic order than classical backward DP. In the worst case $K=\Theta(T)$, its complexity
becomes
$
K|\mathcal S|^2(T+|\mathcal A|)
=
\Theta(T|\mathcal S|^2|\mathcal A|),
$
and hence the two methods have the same asymptotic complexity order. By contrast, if $K=o(T)$, the ratio above converges to zero, implying that the ideal stage-parallel PI bound is asymptotically smaller than the
backward DP bound. The preceding comparison yields the following corollary.

\begin{corollary}
\label{corol:complexity_PI_DP}
The ideal stage-parallel PI bound is smaller than the classical backward DP bound whenever
\[
K < \frac{T|\mathcal A|}{T+|\mathcal A|}.
\]
Furthermore, if $|\mathcal A|\ge T$, the bound $K\le T$  implies that PI is no worse than backward DP in asymptotic order; in the worst case $K=\Theta(T)$, the two bounds have the same asymptotic order, while for $K=o(T)$ the ideal stage-parallel PI bound is asymptotically smaller.
\end{corollary}

The superior scalability and computational efficiency of PI over DP are empirically verified in Section~\ref{sec:exp_PI&DP}, particularly for problems with large action spaces and long time horizons. In practice,
the number of PI iterations $K$ is typically much smaller than both $T$ and $|\mathcal{A}|$. Furthermore, Section~\ref{sec:bound_PI} derives another upper bound on $K$, which further strengthens the complexity guarantee of PI.

Although both PI and DP are effective solution methods for finite-horizon MDPs, they rely on exact knowledge of the underlying model parameters. In many practical scenarios where such information is unavailable, RL algorithms become necessary. Among these, PG methods constitute one of the most widely studied classes and are closely related to PI. Therefore, their theoretical convergence properties in finite-horizon settings warrant further investigation.

In the next section, we study the PPG method in the finite-horizon setting and show that it converges to the optimal policy at a linear rate while maintaining monotonic improvement. Notably, unlike the infinite-horizon discounted case—where the Bellman operator is a $\gamma$-contraction, which directly implies the linear convergence of PI—the finite-horizon setting does not admit an analogous contraction property. This absence makes the establishment of linear convergence guarantees for PPG and PI methods in this setting considerably nontrivial.

\section{Policy Gradient and Connections to Policy Iteration}
\label{sec:policy_gradient}
In this section, we first present the PG formula for finite-horizon MDPs and establish the global optimality of first-order stationary points under the direct policy parameterization. We then analyze the convergence of PPG under any positive constant step size. Finally, we examine its connection to PI and derive a gap-dependent iteration bound for PI.
Without loss of generality, we assume that the reward function satisfies $r \in [0,1]$ throughout this section.

We introduce Assumption~\ref{assume:state_visiting} on the state-visitation distribution in this section, which ensures that every state remains reachable with positive probability under the policies considered. Related PG studies employ various forms of coverage or distribution-mismatch conditions in both finite-horizon MDPs \citep{kleinbeyond, chen2024landscape} and infinite-horizon settings \citep{agarwal2021theory, bhandari2024global}, although their precise formulations differ. We adopt a uniform lower bound \(\lambda\) because it provides a policy-independent constant needed for the quantitative convergence bounds of PPG.
\begin{assumption}
    \label{assume:state_visiting}
    For any policy $\pi\in \Pi$, stage $t\in \mathcal{T}$ and state $s\in\mathcal{S}_t$, the state-visitation distribution $\rho_t^\pi(s)$ satisfies $\rho_t^\pi(s)\ge\lambda>0$.
\end{assumption}

\subsection{Policy Gradient and Optimality}
The policy is parameterized by $\theta = (\theta_0, \ldots, \theta_{T-1})$, where $\theta_t \in \Theta_t$, and the overall parameter space is given by $\Theta =\Theta_0 \times \cdots\times \Theta_{T-1}$. The corresponding policy space is given by $\Pi_{\theta}=\left\{ \pi^\theta=(\pi_0^\theta,\ldots,\pi_{T-1}^\theta)\right\}$. We  use $J(\theta)$ and $J^{\pi^\theta}$ interchangeably for clarity. When $\Pi_{\theta}$ contains an optimal policy $\pi^{\theta^*}$, any variable associated with $\pi^{\theta^*}$ is denoted by $(\cdot)^{*}$ for brevity.

Analogous to the classical PG theorem for infinite-horizon MDPs in \cite{sutton1999policy}, Lemma~\ref{lemma:policy_gradient} establishes a finite-horizon counterpart, which applies to any continuously differentiable policy parameterization; no particular functional form, such as direct or softmax parameterization, is required. The proof is deferred to Appendix~\ref{app:proof_policy_gradient}. 
\begin{lemma}
\label{lemma:policy_gradient}
      Consider a finite-horizon MDP with a continuously differentiable policy parameterization $\theta$. Then the gradient of the performance function $J(\theta)$ is given by
\begin{equation*}
    \nabla_{\theta}J(\theta)= \sum\limits_{t=0}^{T-1}\mathbb{E}_{s \sim \rho_t^{\pi^\theta}}\left[ \sum\limits_{a\in \mathcal{A}_s}\nabla_\theta\pi_t^{\theta}(a|s) Q_t^{\pi^{\theta}}(s,a) \right].
\end{equation*}
\end{lemma}
Subsequently, we consider the direct policy parameterization, where the policy probabilities themselves are treated as optimization variables, i.e., $
\theta_{t,s,a}\equiv \pi_t(a|s)$.
Under this parameterization, the gradient formula in Lemma~\ref{lemma:policy_gradient}
simplifies to
\begin{equation}
\label{eq:direct_gradient}
\frac{\partial J(\theta)}
{\partial \theta_{t,s,a}}
=
\rho_t^{\pi^\theta}(s)
Q_t^{\pi^\theta}(s,a).
\end{equation}

\noindent  To quantify the convergence properties of PG algorithms under direct policy parameterization, we next introduce first-order stationary points in Definition~\ref{def:first_order}.
\begin{definition}
\label{def:first_order}
    A policy $\pi^{\theta}$ is a first-order stationary point if it satisfies
    \begin{equation}
        (\theta'-\theta)^\top\nabla J(\theta)\le0, \quad \forall \theta'\in \Theta.
        \label{eq:stationary_point}
    \end{equation}
\end{definition}
Consequently, we characterize the optimality of first-order stationary points for finite-horizon MDPs, as formalized in Theorem~\ref{thm:optimal_point}. The proof is presented in Appendix~\ref{app_proof_optimal_point}. Notably, the proof of Theorem~\ref{thm:optimal_point} relies solely on the performance difference formula~\eqref{eq:perf_diff} 
and the PG formula~\eqref{eq:direct_gradient}, 
without invoking the gradient domination inequality commonly used in prior works.

\begin{theorem}
\label{thm:optimal_point}
    For a finite-horizon MDP under the direct policy parameterization, a feasible policy \(\pi^\theta\) is a first-order stationary point if and only if it is globally optimal.
\end{theorem}

\begin{remark}
         The proof of Theorem~\ref{thm:optimal_point} demonstrates that, for  MDPs with direct policy parameterization, all higher-order effects of policy perturbations leave the local advantage function unchanged. Instead, these effects are entirely captured by the dynamics of the occupancy measure, while the improvement direction remains governed by the first-order advantage function.
\end{remark}

    To formalize this observation, let $\bar{\pi}$ be the reference policy and $\pi'$ be a perturbed policy. Using Equations \eqref{eq:direct_gradient} and \eqref{eq:prove_stationary_point_1}, a first-order expansion of $J(\pi')$ around $\bar{\pi}$ yields
    \begin{equation}\nonumber
  J(\pi')=J(\bar{\pi})+\sum_{t,s}\rho_t^{\bar{\pi}}(s)\sum_a\pi'_t(a|s)A_t^{\bar{\pi}}(s,a)+O(\|\pi'-\bar{\pi}\|^2).
\end{equation}
Combining this expansion with the performance difference formula (\ref{eq:perf_diff}) gives
\begin{equation*}
\sum_{t,s} \big(\rho_t^{\pi'}(s)-\rho_t^{\bar{\pi}}(s)\big)
\sum_a \pi'_{t}(a|s) A_t^{\bar{\pi}}(s,a)
=
O(\|\pi'-\bar{\pi}\|^2).
\end{equation*}

\begin{remark}
Some state-coverage condition is necessary for the sufficiency direction of Theorem~\ref{thm:optimal_point}, although the uniform condition in Assumption~\ref{assume:state_visiting} is stronger than necessary. If a state that is relevant under an improving or optimal policy has zero visitation probability under the current policy, the corresponding policy-gradient component vanishes. Consequently, a suboptimal policy may satisfy the first-order stationarity condition. A weaker sufficient condition is the occupancy-support relation
$\rho_t^{\pi^*}\ll\rho_t^{\pi^\theta},\forall t\in\mathcal T$, for some optimal policy $\pi^*$.
\end{remark}

\begin{remark}
    This analytical approach can be extended to infinite-horizon MDPs. Unlike gradient dominance-based analyses, our method leverages the structural properties of the performance difference and the PG formulas, both of which admit analogous formulations and structural properties in infinite-horizon MDPs.
\end{remark}

The previous analysis establishes that every first-order stationary point corresponds to a globally optimal policy under the direct policy parameterization. Building on this foundation, the next subsection focuses on the PPG method and studies its convergence properties in finite-horizon MDPs.

\subsection{Projected Policy Gradient with Constant Step Sizes}
This section establishes the monotonicity and non-asymptotic convergence properties of the PPG method for any constant step size in finite-horizon MDPs. 
In addition, we derive an upper bound on the number of PPG iterations. 
For a given optimal policy $\pi^*$, we define  $\nu:=\max\limits_{t\in \mathcal{T},s\in \mathcal{S}_t}\rho_t^*(s)$, and denote the set of optimal actions at stage $t$ and state $s$ by $\mathcal{A}_{t,s}^*$. We also define the minimum optimality gap by
$\Delta:=\min\limits_{t\in\mathcal T,
    s\in\mathcal{S}_t}
\ \min\limits_{a\in\mathcal A_s\setminus\mathcal A_{t,s}^*} \left|A_t^*(s,a)\right|.$

\subsubsection{Projected policy gradient}
Since the parameters under direct policy parameterization must satisfy the constraints $\sum\limits_{a \in \mathcal{A}_s} \theta_{t,s,a}=1$, for all $t\in \mathcal{T}$ and $ s \in \mathcal{S}_t$, we consider the PPG method. In PPG, the policy parameters are first updated along the performance gradient and then projected onto the feasible set $\Theta_{t}$ via $\text{Proj}_{\Theta_t}(\theta_t):=\mathop{\arg\min}\limits_{x \in \Theta_t}\|x-\theta_t \|$, yielding
\begin{equation*}
    \theta_t'=\text{Proj}_{\Theta_t}(\theta_t+\alpha \nabla_{\theta_t}J(\theta)), \quad \alpha >0,
\end{equation*}
where $\alpha$ denotes the step size. Combining this update with Lemma~\ref{lemma:policy_gradient}, we obtain
\begin{align*}
    \pi_{t}^{\theta'}(\cdot|s) &= \text{Proj}_{\mathcal{P}(\mathcal{A}_s)}\Big( \pi_{t}^\theta(\cdot|s)+\alpha\rho_t^{\pi^\theta}(s)Q_t^{\pi^\theta}(s,\cdot) \Big) \\
    &= \text{Proj}_{\mathcal{P}(\mathcal{A}_s)}\Big( \pi_{t}^{\theta}(\cdot|s)+\alpha\rho_t^{\pi^\theta}(s)A_t^{\pi^\theta}(s,\cdot) \Big), \quad \forall t\in\mathcal{T},s\in \mathcal{S}_t,
\end{align*}
where the second equality follows from the shift-invariant property of the projection operation according to its definition. For notational convenience, we define  $\alpha_{t,s}^{\pi^\theta}:=\alpha\rho_t^{\pi^\theta}(s)$.

\subsubsection{Convergence properties of PPG}
We first establish a fundamental property of the PPG update rule, which extends Theorem~3.2 in \cite{liu2025convergence} for infinite-horizon MDPs to the finite-horizon setting. 
\begin{lemma}\label{lemma:improve_bound}
For any $t \in \mathcal{T}$, $s \in \mathcal{S}_t$ and $\alpha_{t,s}^{\pi^\theta}>0$, the policy updated by PPG satisfies the following improvement bound:
\begin{equation}
    \sum\limits_{a\in\mathcal{A}_s}\pi_{t}^{\theta'}(a|s)A_t^{\pi^\theta}(s,a)\ge
    \frac{\left(\max\limits_{a}A_{t}^{\pi^\theta}(s,a)\right)^2}
         {\max\limits_{a}A_{t}^{\pi^\theta}(s,a)+\frac{2+5|\mathcal{A}_s|}{\alpha_{t,s}^{\pi^\theta}}},
    \quad \forall t\in\mathcal{T}, s\in \mathcal{S}_t.
    \label{eq:improve_bound}
\end{equation}
\end{lemma} 
Lemma~\ref{lemma:improve_bound} provides a key technical tool for our subsequent monotonic convergence analysis. 
Building on this result, we first establish the monotonic convergence of the PPG method. 
Moreover, combined with the global optimality of first-order stationary points (Theorem~\ref{thm:optimal_point}), 
we conclude that PPG converges to the global optimum in finite-horizon MDPs under any constant step size, as formalized in Theorem~\ref{thm:PG_monotonic_convergence}. The proof is provided in Appendix~\ref{app_proof_PG_monotonic_convergence}.
\begin{theorem}
    \label{thm:PG_monotonic_convergence}
    Suppose that Assumption~\ref{assume:state_visiting} holds. For any initial policy and any constant step size $\alpha>0$, the performance sequence $\{J^{(k)}\}_{k\geq0}$ generated by PPG converges monotonically to the optimal performance value $J^*$. Moreover, 
    \begin{equation}\label{equ:ppg_improve}
         J^{(k+1)} - J^{(k)} 
\;\ge\; \frac{\lambda}{\nu}  \left( \frac{(J^*-J^{(k)})^2}{(J^*-J^{(k)})+C_1(\alpha)} \right),
    \end{equation}
    where the constant $C_1(\alpha)= \frac{T(2+5|\mathcal{A}|)}{\lambda\alpha}$.
\end{theorem}

In what follows, we strengthen our analysis by establishing a linear convergence rate for PPG. 
Substituting the optimal gap $\delta_k^*:=J^* - J^{(k)}$ into \eqref{equ:ppg_improve} directly yields
\begin{equation}\label{equ:ppg_gap_bound}
    \delta_k^* - \delta_{k+1}^* \ge \frac{\lambda}{\nu}  \left( \frac{\delta_k^*}{{\delta_k^*}+C_1(\alpha)} \right) \delta_k^*.
\end{equation}
We note that the function $g(x)=\frac{x}{x+C_1(\alpha)}$ is monotonically increasing on $[0,\infty)$. Thus, as long as $\delta_k^*$ is lower bounded by a positive constant before convergence, the algorithm enjoys a linear convergence rate. To formalize this regime, we characterize a one-step optimality condition in Lemma~\ref{lemma:opt_condition-2}. Subsequently, we establish the linear convergence rate of the PPG algorithm by Theorem~\ref{thm:linear_convergence}. The proofs of Lemma~\ref{lemma:opt_condition-2} and Theorem~\ref{thm:linear_convergence} are deferred to Appendix~\ref{app_proof_opt_condition_2} and Appendix~\ref{app_proof_linear_convergence}, respectively. 

\begin{lemma}
\label{lemma:opt_condition-2}
     If the input policy $\pi$ satisfies
    \begin{equation*}
        \|V_0^*-V_0^\pi\|_\infty\le \frac{\alpha\lambda^3\Delta^2}{2(\lambda+\alpha \Delta)},
    \end{equation*}
    then the updated policy $\pi'$ produced by one PPG step is optimal.
\end{lemma}

\begin{theorem}
\label{thm:linear_convergence}
Suppose that Assumption~\ref{assume:state_visiting} holds.
For PPG with any constant step size \(\alpha>0\),
\[\delta_k^*\leq q_\alpha^k\delta_0^*, \qquad k\geq0,\]
where $ q_\alpha=1-\frac{\lambda}{\nu} \frac{C_2(\alpha)} {C_2(\alpha)+C_1(\alpha)}\in (0,1)$ and $C_2(\alpha)=\frac{\alpha\lambda^4\Delta^2}{2(\lambda+\alpha \Delta)}$.
\end{theorem}

The above analysis implies that the PPG algorithm converges monotonically to the globally optimal policy with a linear convergence rate.
Additionally, combining the linear convergence result in Theorem~\ref{thm:linear_convergence} 
with the one-step optimality condition in Lemma~\ref{lemma:opt_condition-2}, 
we derive an upper bound on the number of PPG iterations in Theorem~\ref{thm:finite_itr_PPG}, and its proof is deferred to Appendix~\ref{app_proof_finite_itr_PPG}. 
\begin{theorem}
    With any constant step size $\alpha>0$, PPG reaches an optimal policy after at most 
    \begin{equation*}
        k_0= \left\lceil \frac{\log (\alpha\lambda^4\Delta^2)-\log 2T(\lambda+\alpha\Delta)}{\log q_\alpha} \right\rceil +1
    \end{equation*}
    iterations.
    \label{thm:finite_itr_PPG}
\end{theorem}

\subsection{Iteration Complexity of PI}
\label{sec:bound_PI}
Since $\max\limits_{a\in \mathcal{A}_s} A_t^{\pi^\theta}(s,a)\ge \sum\limits_{a\in\mathcal{A}_s}\pi_{t}^{\theta'}(a|s)A_t^{\pi^\theta}(s,a)$, combining this with~\eqref{eq:improve_bound} shows that any limit point of the PPG update as $\alpha\to\infty$ assigns probability only to greedy actions, coinciding with the deterministic policy-improvement step in Algorithm~\ref{alg:policy_iteration} when the greedy action is unique at every stage and state. We next return to PI and derive a gap-dependent iteration bound through a direct analysis of greedy policy improvement. The following lemma provides a sufficient condition under which a greedy update selects only optimal actions. The proof is deferred to Appendix~\ref{app_proof_opt_a_support}. 

\begin{lemma}
\label{lemma:opt_a_support}
    For a given stage $t$ and $V \in \mathbb{R}^{|\mathcal{S}_{t+1}|}$, define
    \begin{equation*}
    Q_t^V(s,a) 
    := \mathbb{E}_{s' \sim P_t(\cdot|s,a)} \big[ r_t(s,a) + V(s') \big], 
    \quad \forall s \in \mathcal{S}_t, \; a \in \mathcal{A}_s.
    \end{equation*}
    If $\|V_{t+1}^*-V \|_\infty<\frac{\Delta}{2}$, then $\mathop{\arg\max}\limits_a Q_t^V(s,a)\subseteq \mathcal{A}_{t,s}^*, \forall s \in \mathcal{S}_t$. Therefore, every greedy decision rule induced by $Q_t^V$ is optimal at stage $t$.
\end{lemma}


Combining Lemma~\ref{lemma:opt_a_support} with a direct performance-improvement bound for PI yields the iteration bound in Theorem~\ref{thm:itr_bound_pi}. The proof is provided in Appendix~\ref{app_proof_itr_bound_pi}. The resulting bound depends on \(\lambda,\Delta,\nu\), and \(T\) and complements the horizon-based guarantee in Theorem~\ref{thm:PI_convergence}. Depending on the problem parameters, either bound may provide the tighter guarantee.

\begin{theorem}
    \label{thm:itr_bound_pi}
    The proposed PI method reaches an optimal policy after at most
    \begin{equation*}
        k_0=\min\left\{ \left\lceil \frac{\log\frac{\lambda\Delta}{2T}}{\log\left(1-  \frac{\lambda}{\nu}\right)} \right\rceil+1, T \right\}
    \end{equation*}
    iterations when $0<\lambda<\nu$. If $\lambda=\nu$, one PI update is sufficient to attain optimality.
\end{theorem}

\begin{remark}
The PI iteration bound in Theorem~\ref{thm:itr_bound_pi} can be smaller than the PPG bound in Theorem~\ref{thm:finite_itr_PPG} even as
$\alpha\to\infty$. This is because Lemma~\ref{lemma:opt_a_support} only requires the value-function error to be small enough so that the greedy Bellman update still selects optimal actions, leading to the gap threshold $\frac{\Delta}{2}$. In contrast, Lemma~\ref{lemma:opt_condition-2} requires the projection step to eliminate all suboptimal actions. Its stage-wise sufficient threshold $ \frac{\alpha\lambda^2\Delta^2}{2(\lambda+\alpha \Delta)}$ (see Appendix~\ref{app_proof_opt_condition_2}) converges to $\frac{\lambda^2\Delta}{2}$ as $\alpha\to\infty$, which is smaller than $\frac{\Delta}{2}$ when $\lambda<1$. Thus, the sufficient PPG identification condition remains more conservative than the greedy PI condition.
\end{remark}

\begin{remark}
    We note that the parameter $\nu = \max\limits_{t\in \mathcal{T},s\in \mathcal{S}_t}\rho_t^*(s)$ appearing in our theoretical bounds requires prior knowledge of the optimal policy. However, since \(\rho_t^*\) is a probability distribution, $\nu \le 1$ (equality holds when $|\mathcal{S}_t|=1$ for some stage $t$), all the aforementioned theoretical results can be safely relaxed by replacing $\nu$ with 1. 
\end{remark}

\section{Numerical Experiments in Inventory Models}
\label{sec:experiments}
We consider a finite-horizon inventory system with Markov-modulated demand. Let \(i_t\in\mathcal I\) denote the exogenous demand state in period \(t\). The process \(\{i_t\}_{t=0}^{T-1}\) follows a time-homogeneous Markov chain with transition matrix \(P^I\). For each \(i\in\mathcal I\), the transition vector \(P^I(\cdot\mid i)\) is drawn independently from a Dirichlet distribution with parameter vector \((2,\ldots,2)\). The initial demand state follows the stationary distribution of \(P^I\).
Conditional on \(i_t\), demand $d_t$ follows a uniform distribution on  $\operatorname{Unif}[\ell_{i_t},u_{i_t}]$, where the two endpoints are independently generated from the discrete uniform distribution on \(\operatorname{Unif}[1,D_{\max}]\) and reordered such that \(\ell_i\leq u_i\). The state-dependent demand distributions remain fixed over the planning horizon. 
For computation, the demand is restricted to a finite discrete set $\mathcal D=\{1,\ldots,D_{\max}\}$.

Let \(e_t\) denote the inventory level before ordering in period \(t\), where \(e_t<0\) represents backlogged demand. After observing \((e_t,i_t)\), the decision maker selects an order quantity
$a_t\in \{0,1,\ldots,A_{\max}\}$. Demand \(d_t\) is then realized. The inventory evolves according to
$e_{t+1}=e_t+a_t-d_t$. The single-period cost consists of four components: a fixed ordering cost $K\mathbf 1_{\{a_t>0\}}$, a variable purchasing cost $ca_t$, an inventory holding cost $h(e_{t+1})^+$, and a shortage penalty $b(e_{t+1})^-$. Specifically, the cost is defined as $C_t=K\mathbf 1_{\{a_t>0\}} +ca_t +h(e_{t+1})^+  +b(e_{t+1})^-$, where \( (x)^+=\max\{x,0\}\) and \( (x)^-=\max\{-x,0\}\). The cost parameters are set as \(K=8\), \(c=1\), \(h=0.1\), and \(b=1\). The objective is to find a policy $\pi$ to minimize the expected total cost $\mathbb E^\pi\left[\sum_{t=0}^{T-1}C_t\right]$, with no additional terminal cost.

We formulate the problem as a finite-horizon tabular MDP. The state is $s_t=(e_t,i_t)\in\mathcal S=\mathcal E\times\mathcal I$, where
$\mathcal E=\{E_{\min},E_{\min}+1,\ldots,E_{\max}\}$. The action is the order quantity \(a_t\). The one-step reward is defined as the negative of the stage cost, i.e., $r_t(s,a)=-\mathbb E[C_t\mid e_t=e,i_t=i,a_t=a]$. Let \(q_i(d)=\Pr(d_t=d\mid i_t=i)\) denote the discretized conditional demand probability and let \(\Gamma(\cdot)\) denote projection onto the nearest inventory level in \(\mathcal E\). The transition probability is $P\big((e',j)\mid(e,i),a\big)
=P^I(j\mid i) \sum\limits_{d\in\mathcal D} q_i(d)\, \mathbf 1 \left\{ e'=\Gamma(e+a-d) \right\}$.

We conduct two sets of experiments using the inventory model to illustrate the main theoretical results for the proposed PI and PPG methods. 
First, we empirically evaluate the time complexity of PI and DP by comparing their computation times 
under various settings where parallelization across decision stages is enabled. 
Second, we examine the monotone, non-asymptotic convergence behavior of PPG, and verify that it approaches PI as the step size becomes sufficiently large. 
All experiments are conducted on a workstation equipped with an AMD 3995WX CPU (128 threads) and 384GB of memory.

We note that Assumption~\ref{assume:state_visiting} is a sufficient state-coverage condition for the theoretical analysis of PPG. The inventory instances considered do not necessarily satisfy this condition for every feasible policy. Consequently, these
experiments are not intended to verify Assumption~\ref{assume:state_visiting} or the constants in
the associated convergence bounds. Instead, they examine the empirical
behavior and robustness of PPG on a structured control problem
that may lie beyond the sufficient state-coverage conditions of the theory.

\subsection{Runtime Comparison between PI and DP}
\label{sec:exp_PI&DP}
We evaluate the computational efficiency of PI and DP on a series of inventory control instances with parameters $D_{\max}=25$, $E_{\min}=-10$, $E_{\max}=31$, and $|\mathcal{I}|=4$, by varying the action space size $|\mathcal{A}|$ and the horizon length $T$. The experimental results are summarized in Tables~\ref{tab:time_T} and \ref{tab:time_A}. The first three columns report the sizes of the state space, action space, and horizon length, respectively. The remaining columns report the optimal cost, the number of PI iterations required for convergence, the computational times of policy evaluation and policy improvement, the total runtime of PI, and the runtime of DP.

\begin{table}[htbp]
\centering
\caption{{Computation results of PI and DP with various time horizons. }}\label{tab:time_T}
\vspace{0.5em}
\scalebox{0.95}{
\begin{tabular}{ccccccccc}
\hline
\multirow{2}{*}{$|\mathcal{S}|$} & \multirow{2}{*}{$|\mathcal{A}|$} & \multirow{2}{*}{T} & \multirow{2}{*}{\begin{tabular}[c]{@{}c@{}}Optimal \\ Cost\end{tabular}} & \multirow{2}{*}{\begin{tabular}[c]{@{}c@{}}PI\\ Iter\end{tabular}} & \multicolumn{3}{c}{PI Runtime (s)}     & \multirow{2}{*}{\begin{tabular}[c]{@{}c@{}} DP\\ Runtime (s)\end{tabular}} \\ \cline{6-8}
 &  &   &  &  & \begin{tabular}[c]{@{}c@{}}Average Time\\ of Evaluation\end{tabular}  & \begin{tabular}[c]{@{}c@{}}Average Time\\ of Improvement\end{tabular}  & Total   &   \\ \hline
168 & 300 & 20 & 328.1128 & 7 & 0.0085 & 0.4049  & 2.8942  & 1.3355 \\ \hline
168 & 300 & 50 & 844.6491 & 8 & 0.0185 & 0.5497  & 4.5460  & 3.3498  \\ \hline
168 & 300 & 100 & 1705.5864 & 9 & 0.0330 & 0.7000 & 6.5971  & 6.7125 \\ \hline
168 & 300 & 200 & 3433.6076 & 8 & 0.0657 & 1.0577 & 8.9880 & 13.1903 \\ \hline
168 & 300 & 300 & 5149.3300 & 8 & 0.1004 & 1.4157 & 12.1292& 19.9986 \\ \hline
\end{tabular}
}
\end{table}

\begin{table}[htbp]
\centering
\caption{{Computation results of PI and DP with various action spaces.}}\label{tab:time_A}
\vspace{0.5em}
\scalebox{0.95}{
\begin{tabular}{ccccccccc}
\hline
\multirow{2}{*}{$|\mathcal{S}|$} & \multirow{2}{*}{$|\mathcal{A}|$} & \multirow{2}{*}{T} & \multirow{2}{*}{\begin{tabular}[c]{@{}c@{}}Optimal \\ Cost\end{tabular}} & \multirow{2}{*}{\begin{tabular}[c]{@{}c@{}}PI\\ Iter\end{tabular}} & \multicolumn{3}{c}{PI Runtime (s)}                                                                                                                         & \multirow{2}{*}{\begin{tabular}[c]{@{}c@{}}Backward DP\\ Runtime (s)\end{tabular}} \\ \cline{6-8}
&  &  &  & & \begin{tabular}[c]{@{}c@{}}Average Time\\ of Evaluation\end{tabular} & \begin{tabular}[c]{@{}c@{}}Average Time\\ of Improvement\end{tabular} & Total   &    \\ \hline
168 & 20 & 300 & 5718.8967 & 8 & 0.1013 & 0.5931 & 5.5558  & 1.5131  \\ \hline
168 & 50 & 300 & 5149.4657 & 8 & 0.0978 & 0.6498  & 5.9808  & 3.4243 \\ \hline
168 & 100 & 300 & 5149.3300 & 9 & 0.0915 & 0.6706 & 6.8594  & 6.9672 \\ \hline
168 & 200 & 300 & 5149.3300 & 9 & 0.0879 & 1.0264 & 10.0294& 13.5330 \\ \hline
168 & 300 & 300 & 5149.3300 & 8 & 0.0922 & 1.4024 & 11.9578& 20.1580 \\ \hline
\end{tabular}
}
\end{table}

As shown in Table~\ref{tab:time_T}, the optimal cost and the runtime of DP appear to increase approximately linearly with the horizon length $T$. In contrast, the total runtime of PI grows more moderately as $T$ increases. Policy evaluation incurs only a negligible computational cost and scales approximately linearly with $T$, whereas policy improvement constitutes the dominant component of the overall PI runtime. In addition, PI typically converges within only a few iterations. Although DP is more efficient for short horizons, PI becomes increasingly
competitive as the horizon length grows and eventually exhibits better scalability in this experiment. We note that the observed increase in PI policy-improvement time is partly attributable to the overhead of parallel implementation, as well as the limited thread-level concurrency of the computing device.

Table~\ref{tab:time_A} reveals a pattern similar to that observed in Table~\ref{tab:time_T}, but with respect to the growth of the action space rather than the horizon length. As $|\mathcal A|$ increases, the runtime of backward DP grows nearly linearly, whereas PI exhibits a slower growth trend in these instances. In addition, the optimal cost initially decreases as the action space expands and then remains
unchanged once sufficiently many actions are available. This behavior is expected, since a restricted action space may exclude high-quality decisions and thus lead to suboptimal policies.

\begin{figure}[htbp]
    \centering
    \subfloat[Various time horizons ($|\mathcal{S}|=168,|\mathcal{A}|=300$).]{
        \includegraphics[width=0.45\textwidth]{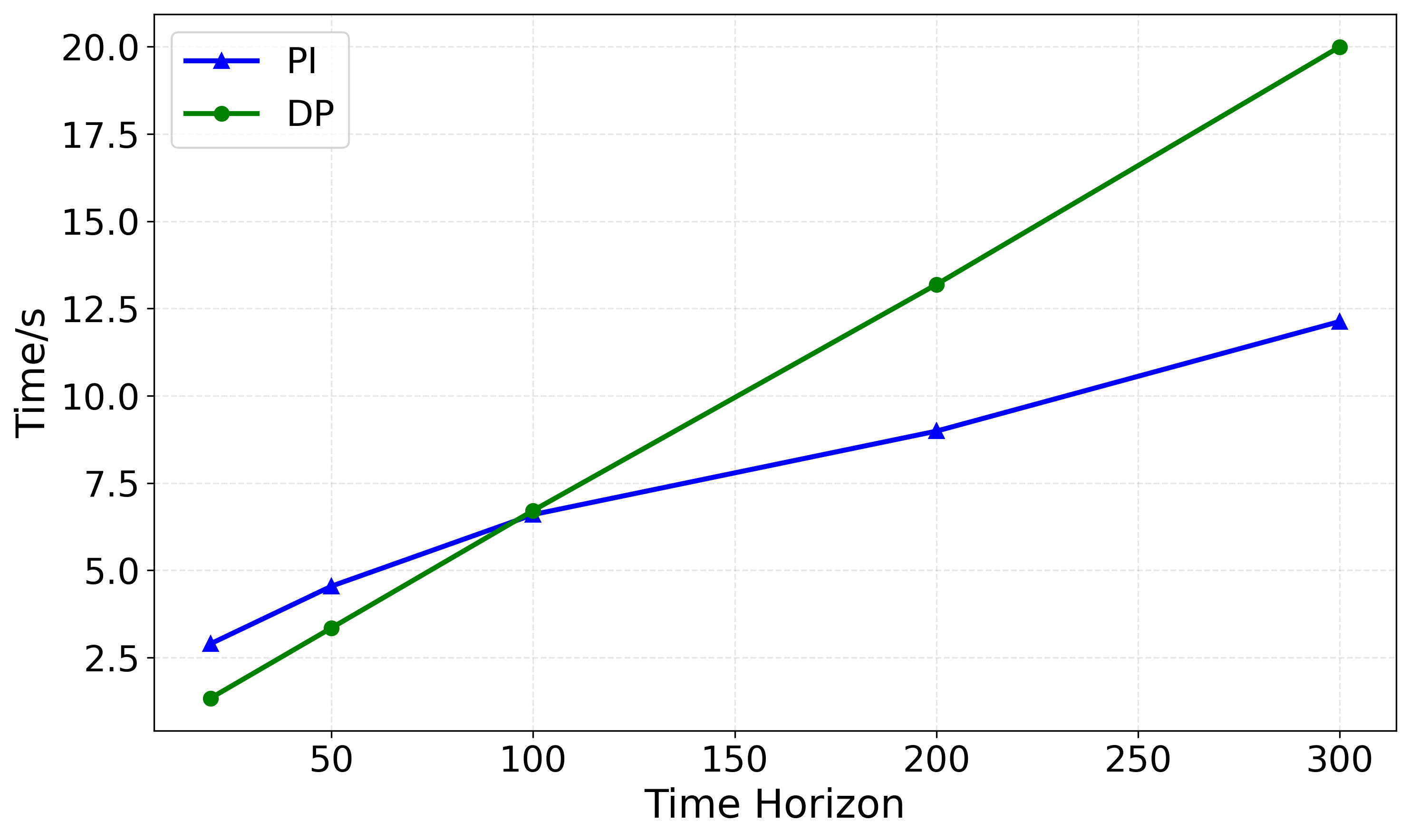}  
        \label{fig:time_T}
    }
    \hfill
    \subfloat[Various action space sizes ($|\mathcal{S}|=168,T=300$).]{
        \includegraphics[width=0.45\textwidth]{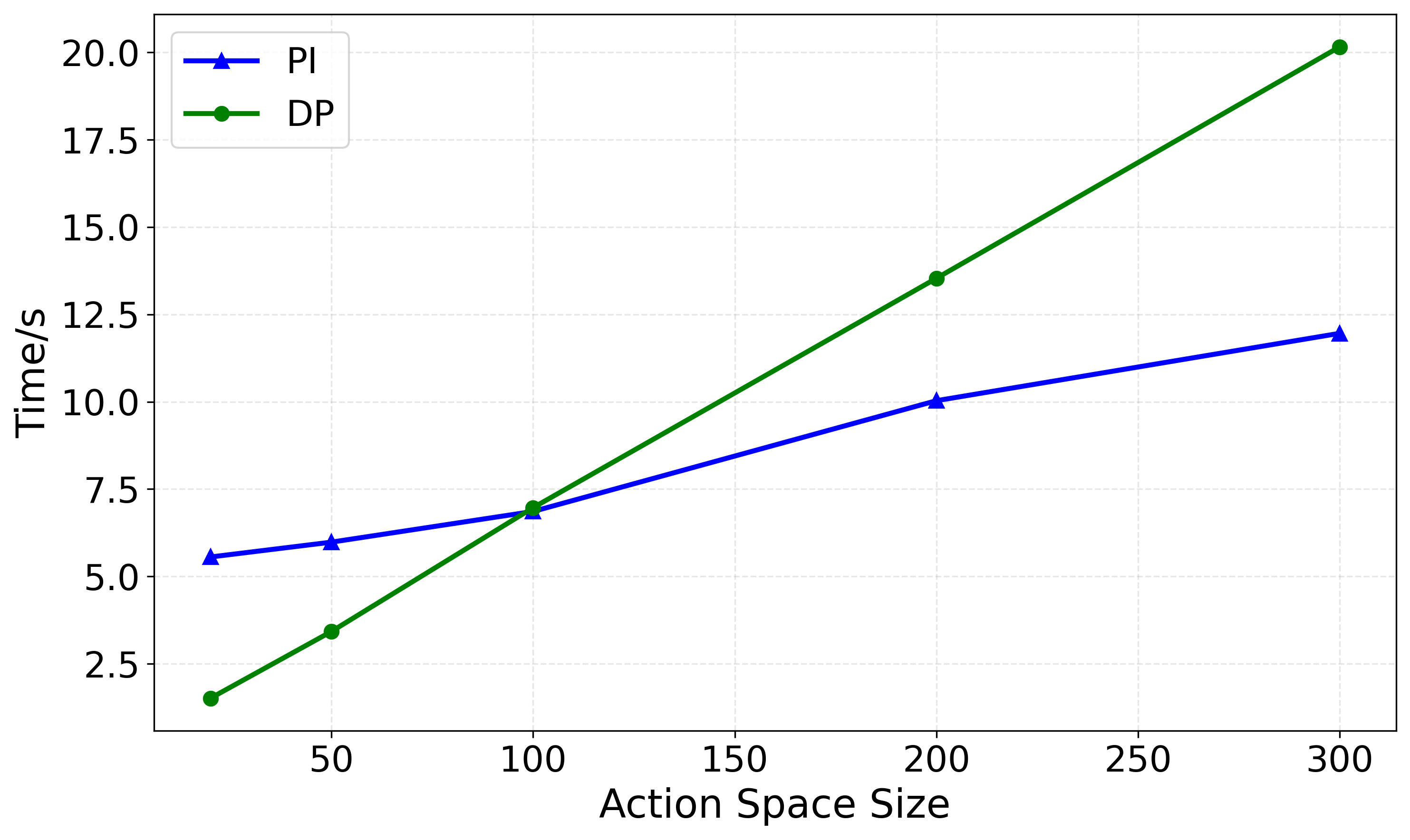}  
        \label{fig:time_A}
    }
    \caption{Computation times of PI and DP in different instances.}
    \label{fig:computation_time}
\end{figure}

Figure~\ref{fig:computation_time} provides a visual comparison of the runtimes of the two methods. The results demonstrate that PI achieves superior scalability in both large-action-space and long-horizon settings, which is consistent with the theoretical complexity analysis presented in Section~\ref{sec:policy_iteration}.

\subsection{Convergence of PI and PPG}
We investigate the convergence behavior of PI and PPG under different step sizes, across a series of inventory cases with parameters $D_{\max}=5$, $E_{\min}=-5$, $E_{\max}=10$, $|\mathcal{I}|=4$ by adjusting the action space $|\mathcal{A}|$ and time horizon $T$. PI and PPG are initialized with the same policy in a particular instance.

\begin{figure}[htbp]
    \centering
    \subfloat[$|\mathcal{S}|=64,|\mathcal{A}|=5,T=5$.]{
        \includegraphics[width=0.31\textwidth]{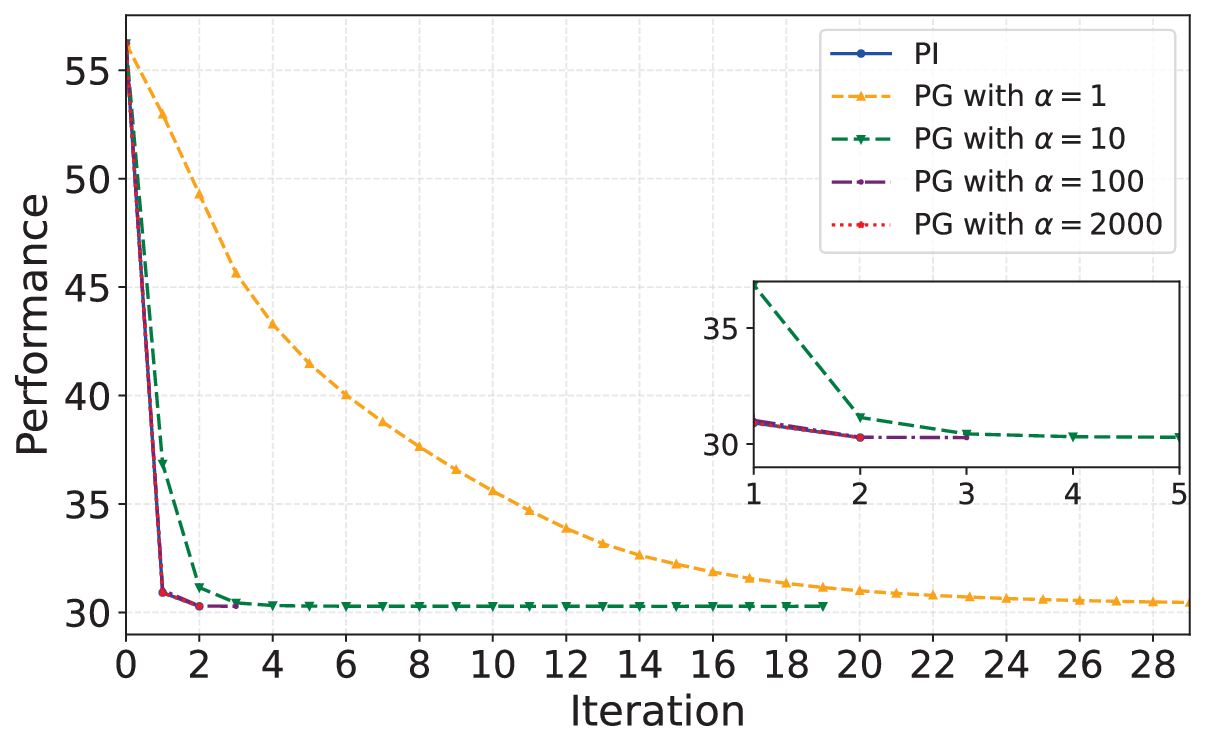}  
        \label{fig:s60_a5_t5}
    }
    \hfill
    \subfloat[$|\mathcal{S}|=64,|\mathcal{A}|=5,T=10$.]{
        \includegraphics[width=0.31\textwidth]{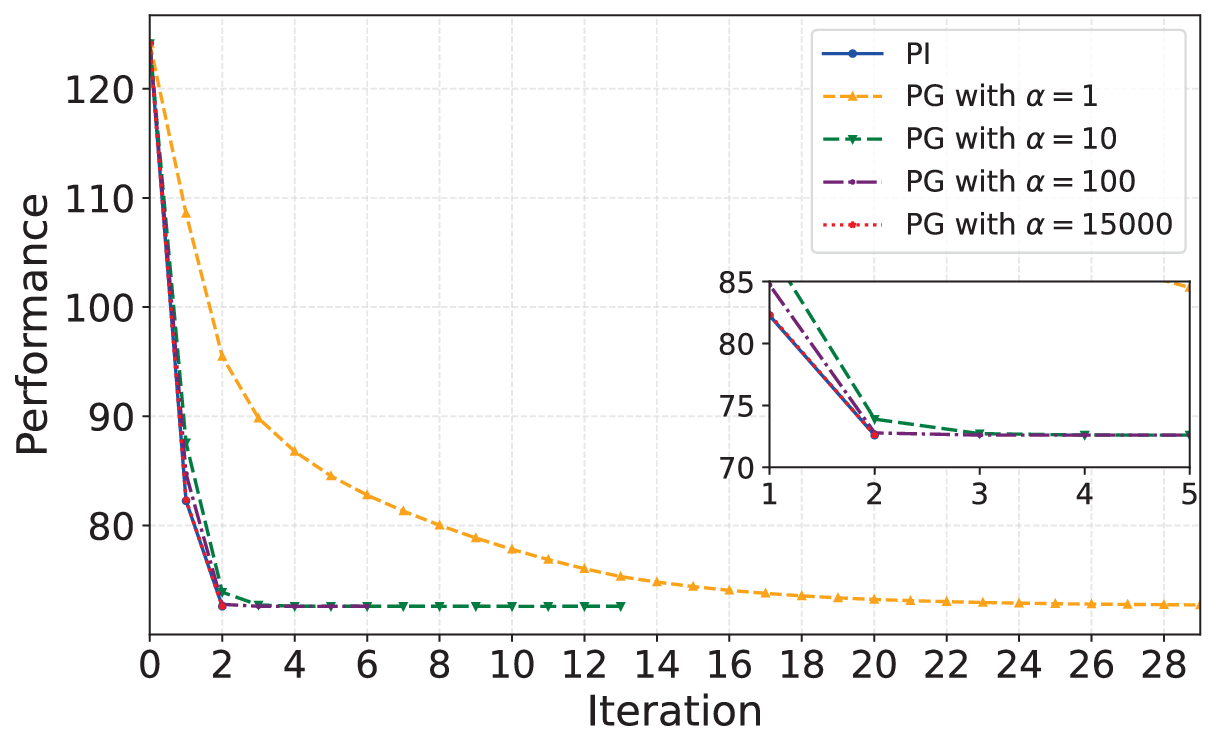}  
        \label{fig:s60_a5_t10}
    }
    \hfill
    \subfloat[$|\mathcal{S}|=64,|\mathcal{A}|=5,T=20$.]{
        \includegraphics[width=0.31\textwidth]{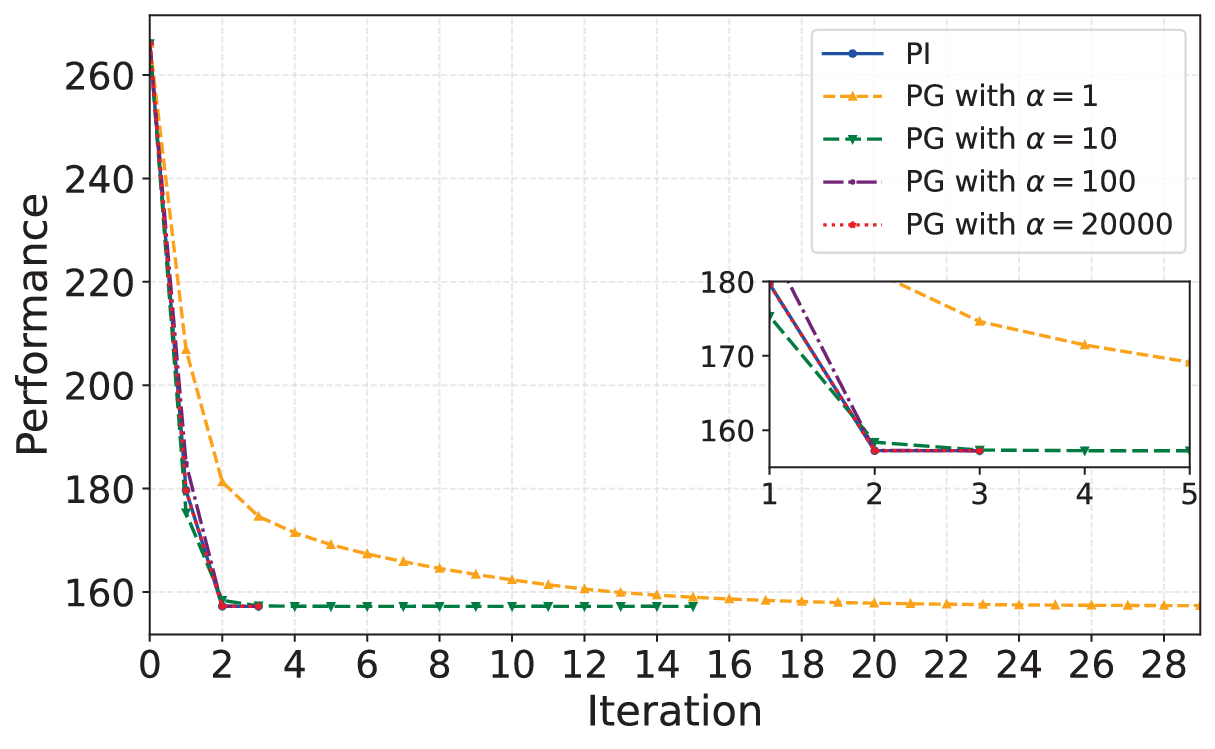}  
        \label{fig:s60_a5_t20}
    }
    \caption{Convergence of PI and PPG in cases with various time horizons.}
    \label{fig:s_60_a5_t}
\end{figure}

\begin{figure}[htbp]
    \centering
    \subfloat[$|\mathcal{S}|=64,|\mathcal{A}|=10,T=5$.]{
        \includegraphics[width=0.31\textwidth]{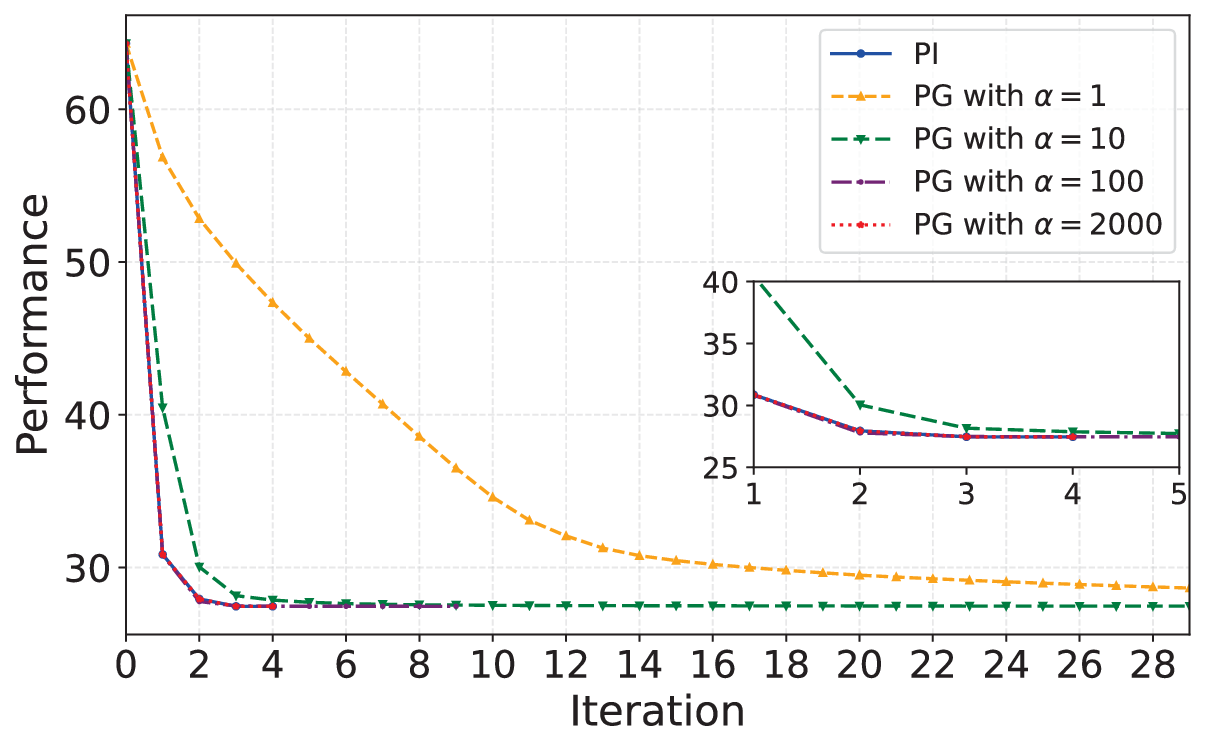}  
        \label{fig:s60_a10_t5}
    }
    \hfill
    \subfloat[$|\mathcal{S}|=64,|\mathcal{A}|=20,T=5$.]{
        \includegraphics[width=0.31\textwidth]{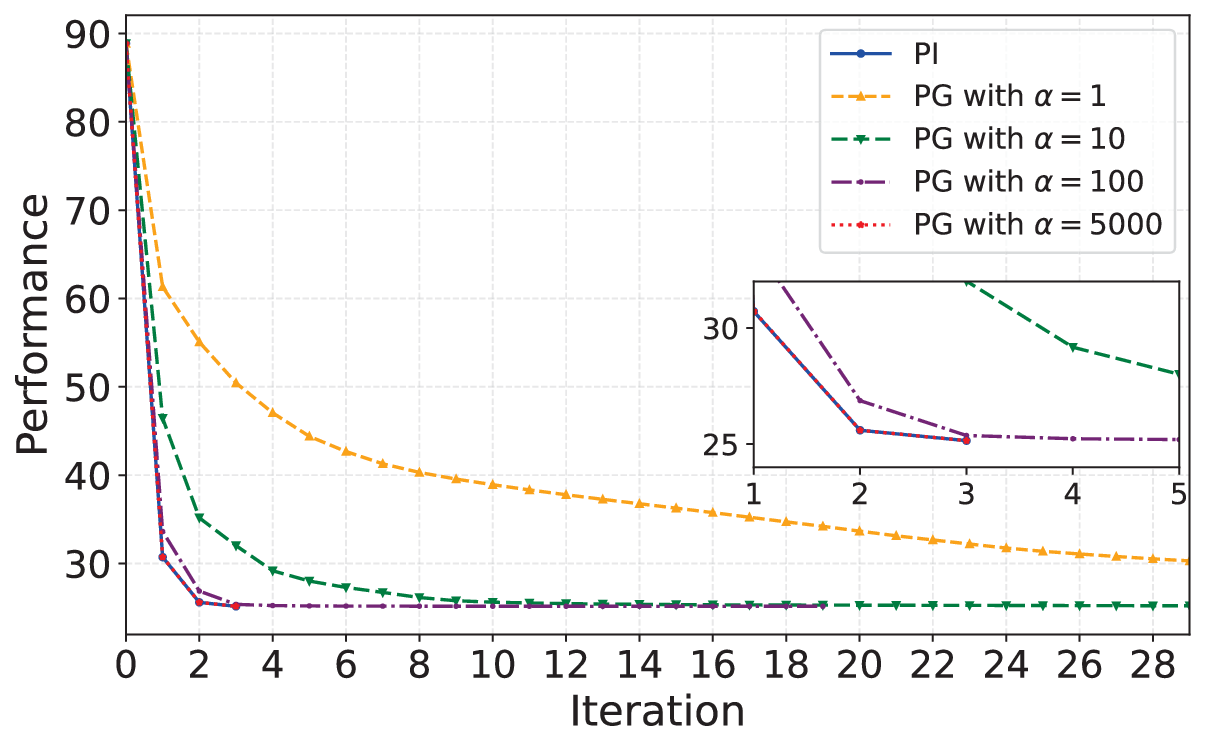}  
        \label{fig:s60_a20_t5}
    }
    \hfill
    \subfloat[$|\mathcal{S}|=64,|\mathcal{A}|=30,T=5$.]{
        \includegraphics[width=0.31\textwidth]{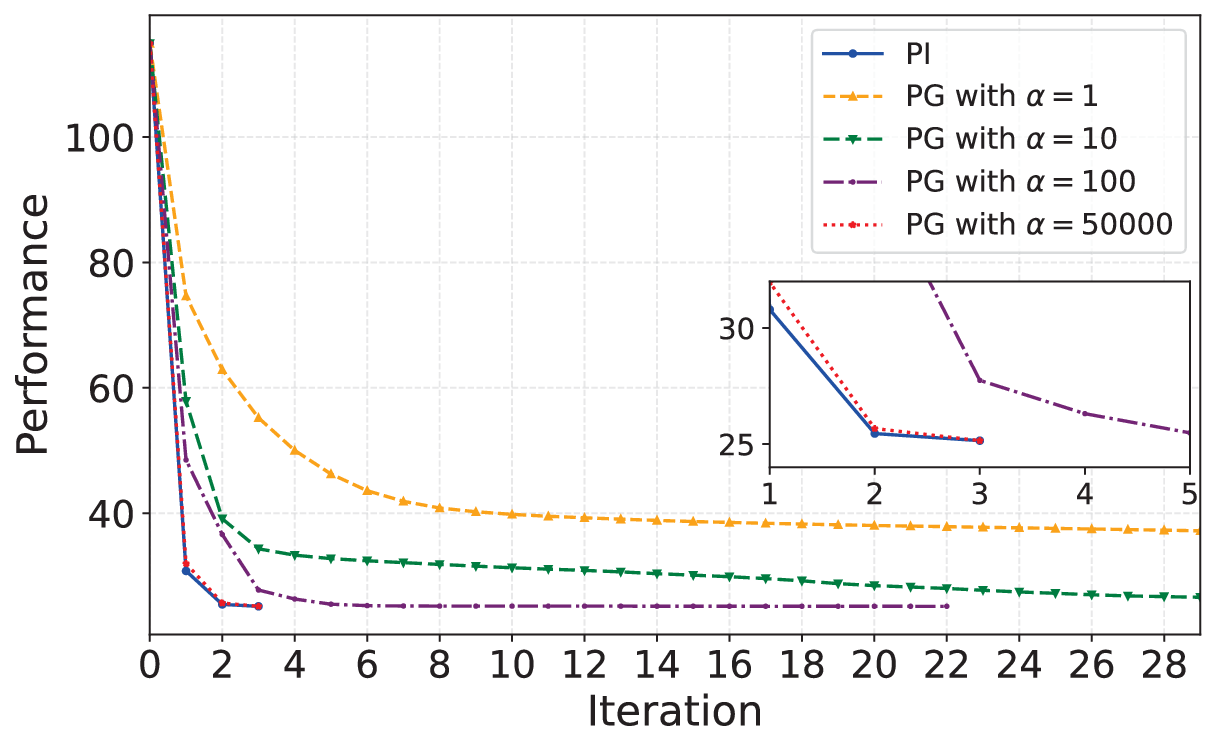}  
        \label{fig:s60_a30_t5}
    }
    \caption{Convergence of PI and PPG in cases with various action space sizes.}
    \label{fig:s_60_a_t5}
\end{figure}

As shown in Figures~\ref{fig:s_60_a5_t} and~\ref{fig:s_60_a_t5}, PI reaches an optimal policy in at most four iterations in all cases. PPG exhibits monotonic convergence in all cases, and its trajectory approaches that of PI as the step size increases. These results are consistent with the qualitative convergence behavior predicted by the theory and demonstrate the empirical robustness of PPG beyond the sufficient state-coverage conditions imposed in our analysis.


An interesting phenomenon can be observed from the convergence curves in Figure~\ref{fig:s60_a5_t20}. After the first PPG iteration, the green curve corresponding to $\alpha=10$ lies at the bottom among all curves, indicating that this variant achieves the largest performance improvement, even exceeding that of PI. At first glance, this may seem counterintuitive. Since $\sum\limits_{a}\pi_{t}^{\theta'}(a|s)A_t^{\pi^\theta}(s,a)\le\max\limits_{a} A_t^{\pi^\theta}(s,a)$, one might expect PI to attain the greatest performance improvement at every iteration due to its greedy policy update. However, the performance difference formula in \eqref{eq:perf_diff} shows that the overall performance improvement depends not only on the local advantage term $\sum_{a}\pi_{t}'(a|s)A_t^{\pi^\theta}(s,a)$ but also on the future state visitation distribution $\rho_t^{\pi'}$. Since $\rho_t^{\pi'}$ depends on the updated policy and evolves differently under PI and PPG, maximizing the local advantage term does not necessarily maximize the overall performance improvement. Consequently, a greedier policy update or a larger step size does not always lead to a larger performance gain, even in the exact model setting.

We further note that PG methods are primarily designed for sample-based RL settings, making them unsuitable for direct comparison with the deterministic time complexity of PI.
Therefore, we omit runtime comparisons and focus instead on convergence behavior. 
\section{Conclusion}
\label{sec:conclusion}

This paper develops a policy-based analysis of finite-horizon tabular MDPs. We first propose a PI method that improves the policy across all stages simultaneously, in contrast to DP, which performs stage-by-stage updates via backward induction. Our analysis shows that this PI method reaches an optimal policy within at most $T$ iterations and offers superior computational efficiency and scalability in MDPs with large action spaces and long horizons with sufficient parallel computational resources. We then demonstrate that any first-order stationary point is optimal under direct policy parameterization without relying on the gradient dominance inequality or PL conditions. We further prove monotonic global convergence of PPG under any positive constant step size and finite-iteration bounds for PPG and PI. 

The analysis framework developed here extends naturally to other combinations of policy parameterizations and gradient-based methods, such as softmax PG and natural PG. We further note that sufficiently small step sizes are often critical for sample-based PG methods for controlling estimation errors and ensuring stable learning in practice. Developing a new analysis framework for sample-based PG methods based on our analytical approach, rather than general nonconvex optimization theory, is therefore both essential and highly desirable.

\bibliographystyle{apalike} 
\bibliography{ref}

\newpage

\section*{Appendix}
\appendix
\section{Proof of Lemma~\ref{lemma:perf_difference}}
\label{app:proof_difference}
\begin{proof}
Given two policies, $\pi'$ and $\pi$, and any initial state distribution $\rho_0$, we have
\begin{align*}
    J^{\pi'}-J^\pi &=\sum\limits_{s\in\mathcal{S}_0}\rho_0(s)[V_0^{\pi'}(s)-V_0^{\pi}(s)] \\
    &=\sum\limits_{s\in\mathcal{S}_0}\rho_0(s)\sum\limits_{a\in \mathcal{A}_{s}}\left[\pi_0'(a|s)Q_0^{\pi'}(s,a)-\pi_0(a|s)Q_0^{\pi}(s,a)\right] \\
    &= \sum\limits_{s\in\mathcal{S}_0}\rho_0(s)\sum\limits_{a\in \mathcal{A}_{s}}\left[\pi_0'(a|s)\big(Q_0^{\pi'}(s,a)- Q_0^\pi(s,a)\big) + \big(\pi_0'(a|s)-\pi_0(a|s)\big)Q_0^\pi(s,a)   \right] \\
    &=\sum\limits_{s\in \mathcal{S}_1}\rho_1^{\pi'}(s)\big(V_1^{\pi'}(s)-V_1^\pi(s)  \big)+ \sum\limits_{s\in\mathcal{S}_0}\rho_0(s)\sum\limits_{a\in \mathcal{A}_{s}} \big(\pi'_0(a|s)-\pi_0(a|s)\big)(A_0^\pi(s,a)+V_0^\pi(s)) \\
    &=\sum\limits_{s\in \mathcal{S}_1}\rho_1^{\pi'}(s)\big(V_1^{\pi'}(s)-V_1^\pi(s)  \big)+ \sum\limits_{s\in\mathcal{S}_0}\rho_0(s)\sum\limits_{a\in \mathcal{A}_{s}} \pi_0'(a|s)A_0^\pi(s,a),
\end{align*}
where the fourth equality follows from $\rho_1^{\pi'}(s')=\sum\limits_{s\in \mathcal{S}_0}\rho_0(s)\sum\limits_{a\in \mathcal{A}_s}\pi_0'(a|s)P_0(s'|s,a)$ for any state $s'\in \mathcal{S}_1$, and the last equality holds since $\sum\limits_{a\in \mathcal{A}_s}\pi_0(a|s)A_0^\pi(s,a)=0$ and $\sum\limits_a\pi_0(a|s)=1$. Comparing the right-hand sides of the first and final expressions, we arrive at the following result by induction:
\begin{align*}
    J^{\pi'}-J^\pi&=\sum\limits_{t=0}^{T-1}\sum\limits_{s\in \mathcal{S}_t}\rho_t^{\pi'}(s)\sum\limits_{a\in \mathcal{A}_s}\pi'_t(a|s)A_t^\pi(s,a) \\
    &=\sum_{t=0}^{T-1} \left( \mathbb{E}_{s_t \sim \rho_t^{\pi'}, a_t \sim \pi_t'(\cdot|s_t)} \left[A_t^{\pi}(s_t,a_t)  \right]\right).
\end{align*}
This completes the proof.
\end{proof}

\section{Proof of Theorem~\ref{thm:PI_convergence}}
\label{app:proof_PI_convergence}
\begin{proof}
    By the policy-improvement rule, $A_t^{(k)} \left(s,\pi_t^{(k+1)}(s)\right)=
\max\limits_{a\in\mathcal A_s}A_t^{(k)}(s,a)
\ge0$ for every $t\in\mathcal T$ and $s\in\mathcal S_t$. Therefore, by Lemma~\ref{lemma:perf_difference},
$J^{(k+1)}-J^{(k)}= \sum\limits_{t=0}^{T-1} \sum\limits_{s\in\mathcal S_t} \rho_t^{(k+1)}(s) A_t^{(k)} \left(s,\pi_t^{(k+1)}(s)\right) \ge0.$
Hence, $\{J^{(k)}\}$ is monotonically nondecreasing. We note that the inequality is strict whenever the policy changes at at least one state that has positive visitation probability under $\pi^{(k+1)}$. 

Next, we show that Algorithm~\ref{alg:policy_iteration} returns a globally optimal deterministic policy within at most $T$ policy-improvement sweeps. Specifically, we prove by induction that, after the $(k+1)$-th PI iteration, the decision rules at stages $t=T-k-1,
\ldots,T-1$ are optimal.

We first consider the case $k=0$ and focus on stage $T-1$. Since $V_T^\pi(\cdot)=0$ for any policy $\pi$,
the advantage function satisfies
\begin{equation}\nonumber
    A_{T-1}^\pi(s,a)=Q_{T-1}^\pi(s,a)-V_{T-1}^\pi(s)=r_{T-1}(s,a)-V_{T-1}^\pi(s).
\end{equation}
Hence, the policy improvement step yields
\begin{equation}\nonumber
    \pi_{T-1}^{(1)}(s) \in \mathop{\arg\max}_{a\in\mathcal A_s}
r_{T-1}(s,a), \quad \forall s\in \mathcal{S}_{T-1},
\end{equation}
which is precisely the optimal decision rule at stage $T-1$.

Now, suppose that after iteration $k+1$, the decision rules at stages
$t=T-k-1,\dots,T-1$ are optimal. Consequently, the corresponding value functions satisfy
$V_t^{(k+1)} = V_t^*$ at these stages.
Consider iteration $k+2$ at stage $T-k-2$. Since 
the value function $V_{T-k-1}^{(k+1)}=V_{T-k-1}^*$ is optimal by policy evaluation, the policy improvement step computes
\begin{equation}\nonumber
    \pi_{T-k-2}^{(k+2)}(s) \in \mathop{\arg\max}_{a\in\mathcal A_s}
\left\{r_{T-k-2}(s,a)+\sum_{s'}P_{T-k-2}(s'|s,a)V_{T-k-1}^*(s')
\right\},
\end{equation}
which coincides with the Bellman optimal decision rule at stage $T-k-2$.
Hence, stage $T-k-2$ also becomes optimal after iteration $k+2$.

By induction, after at most $T$ iterations, the decision rules at all stages become optimal.
Therefore, the number of PI iterations satisfies $K\le T$. This completes the proof.
\end{proof}

\section{Proof of Lemma~\ref{lemma:policy_gradient}}
\label{app:proof_policy_gradient}
\begin{proof}
    Because the state and action spaces are finite and the policy parameterization is continuously differentiable, all quantities involved are finite sums of continuously differentiable functions. Therefore, differentiation can be interchanged with the relevant expectations.
    For the performance function $J(\theta)$, we have
    \begin{align*}
        \nabla_{\theta}J(\theta) &=  \mathbb{E}_{s\sim\rho_0}\nabla_\theta V_0^\theta(s) \\
        &=\mathbb{E}_{s\sim\rho_0}\left[\nabla_{\theta}\Big(\sum\limits_{a\in \mathcal{A}_s}\pi_0^\theta(a|s) Q_0^\theta(s,a)\Big)\right] \\
        &= \mathbb{E}_{s\sim\rho_0}\left[\sum\limits_{a\in \mathcal{A}_s}\Big(\nabla_\theta\pi_0^\theta(a|s)Q_0^\theta(s,a)+ \pi_0^\theta(a|s)\nabla_\theta Q_0^\theta(s,a)\Big)\right] \\
        &=\mathbb{E}_{s\sim\rho_0} \left[ \sum\limits_{a\in \mathcal{A}_s}\nabla_\theta\pi_0^\theta(a|s)Q_0^\theta(s,a)\right]+\mathbb{E}_{s\sim\rho_0} \left[\sum\limits_{a\in \mathcal{A}_s}\pi_0^\theta(a|s)\sum\limits_{s'\in \mathcal{S}_1}P_0(s'|s,a)\nabla_\theta V_1^\theta(s') \right] \\
        &= \mathbb{E}_{s\sim\rho_0} \left[ \sum\limits_{a\in \mathcal{A}_s}\nabla_\theta\pi_0^\theta(a|s)Q_0^\theta(s,a)\right] + \mathbb{E}_{s\sim\rho_1^\theta}\nabla_\theta V_1^\theta(s) \\
        &= \sum\limits_{t=0}^{T-1} \sum\limits_{s\in \mathcal{S}_t}\rho_t^\theta(s)\left[ \sum\limits_{a\in \mathcal{A}_s}\nabla_\theta\pi_t^\theta(a|s)Q_t^\theta(s,a)\right],
    \end{align*}
    where the last equality follows by induction. This completes the proof.
\end{proof}

\section{Proof of Theorem~\ref{thm:optimal_point}}
\label{app_proof_optimal_point}
\begin{proof}
    First, it is straightforward that any optimal policy $\pi^{\theta^*}$ must satisfy first-order stationarity; otherwise, there would exist a perturbation of $\theta^*$ that improves the objective, contradicting the optimality of $\pi^{\theta^*}$.

    Next, consider a first-order stationary point $\pi^{\theta}$ and an arbitrary feasible policy $\pi^{\theta'}$. Substituting  (\ref{eq:direct_gradient}) into  (\ref{eq:stationary_point}) yields  
    \begin{align}
        &\sum\limits_{t=0}^{T-1}\sum\limits_{s\in \mathcal{S}_t} \sum\limits_{a\in\mathcal{A}_s} \rho_t^{\pi^{\theta}}(s)\left[ (\theta'_{t,s,a}-\theta_{t,s,a})Q_t^{\pi^\theta}(s,a)\right] \notag\\
        & = \sum\limits_{t=0}^{T-1}\sum\limits_{s\in \mathcal{S}_t} \sum\limits_{a\in\mathcal{A}_s} \rho_t^{\pi^{\theta}}(s)\left[ \theta'_{t,s,a}(Q_t^{\pi^\theta}(s,a)-V_t^{\pi^\theta}(s))\right]                               \notag\\
        & =\sum\limits_{t=0}^{T-1}\sum\limits_{s\in \mathcal{S}_t} \sum\limits_{a\in\mathcal{A}_s} \left[ \rho_t^{\pi^{\theta}}(s) \theta'_{t,s,a}A_t^{\pi^\theta}(s,a)\right] \label{eq:prove_stationary_point_1} \\
        & \le 0, \notag
    \end{align}
    where the first equality follows from $\sum\limits_{a\in\mathcal{A}_s}\theta_{t,s,a}Q_t^{\pi^{\theta}}(s,a)=V_t^{\pi^\theta}(s)$ and $\sum\limits_{a\in\mathcal{A}_s}\theta'_{t,s,a}=1$. For any given $(t',s',a') \in \mathcal T \times \mathcal S \times A$, we construct a policy $\theta'$ by
    \begin{equation}
    \nonumber
       \theta'_{t,s,a}= 
     \begin{cases}
     1, & (t,s,a)=(t',s',a'), \\
     0, & (t,s)=(t',s'), a \neq a', \\
     \theta_{t,s,a}, & \text{otherwise}.
\end{cases}
    \end{equation}
Substituting this $\theta'$ into \eqref{eq:prove_stationary_point_1} and using  $\sum\limits_{a \in \mathcal A_s}\theta_{t,s,a}A_{t}^{\pi^\theta}(s,a)=0$ for all $(t,s) \in \mathcal T \times \mathcal S$ directly yields $\rho_{t'}^{\pi^{\theta}}(s')A_{t'}^{\pi^\theta}(s',a') \le 0$. Since $\rho_{t'}^{\pi^{\theta}}(s')>0$, we obtain $A_{t'}^{\pi^\theta}(s',a')\le 0$. Together with the performance difference formula~(\ref{eq:perf_diff}), this implies that $\pi^\theta$ is globally optimal.
\end{proof}

\section{Proof of Theorem~\ref{thm:PG_monotonic_convergence}}
\label{app_proof_PG_monotonic_convergence}
\begin{proof}
    For notational simplicity, we write  $A_{t,s,a}^{(k)}:= A_t^{(k)}(s,a)$.
  By the performance difference formula in \eqref{eq:perf_diff} and Inequality~(\ref{eq:improve_bound}), we have
    \begin{align}
        J^{(k+1)}-J^{(k)} &=\sum\limits_{t=0}^{T-1}\sum\limits_s \rho_t^{(k+1)}(s)\sum\limits_a \pi_t^{(k+1)}(a|s) A^{(k)}_t(s,a)  \notag\\
        & \ge \sum\limits_{t=0}^{T-1}\sum\limits_s \rho_t^{(k+1)}(s) \left[ \frac{(\max\limits_{a}A_{t,s,a}^{(k)})^2}{\max\limits_{a}A_{t,s,a}^{(k)}+\frac{2+5|\mathcal{A}_s|}{\alpha_{t,s}^{(k)}}} \right] \notag\\
        &\ge \sum\limits_{t=0}^{T-1}\sum\limits_s \rho_t^{(k+1)}(s) \left[ \frac{(\max\limits_{a}A_{t,s,a}^{(k)})^2}{\max\limits_{a}A_{t,s,a}^{(k)}+\frac{2+5|\mathcal{A}|}{\lambda\alpha}} \right] \notag\\
        & = \sum\limits_{t=0}^{T-1}\sum\limits_s \rho_t^{(k+1)}(s) \left[f\Big(\max_a A_{t,s,a}^{(k)} \Big) \right], \notag
    \end{align}
    where $f(x):=\frac{x^2}{x+\frac{2+5|\mathcal{A}|}{\lambda\alpha}}$ is monotonically increasing and convex on $[0,\infty)$, and the second inequality  follows from $\alpha_{t,s}^{(k)}=\alpha\rho^{(k)}_t(s)\ge\alpha\lambda$ and $|\mathcal{A}_s| \le |\mathcal{A}|$. Moreover,
    \begin{align}
        J^{(k+1)}-J^{(k)} 
        & \ge \sum\limits_{t=0}^{T-1} \left\| \frac{\rho_t^*}{\rho_t^{(k+1)}}\right\|^{-1}_\infty \sum\limits_{s}\rho_t^*(s)f\Big(\max\limits_a A_{t,s,a}^{(k)} \Big) \notag\\
        &\ge  \frac{\lambda}{\nu}\sum\limits_{t=0}^{T-1}\sum\limits_{s}\rho_t^*(s) f\Big(\max\limits_a A_{t,s,a}^{(k)} \Big) \notag \\
        &\overset{(a)}{\ge} T \cdot  \frac{\lambda}{\nu} \cdot f\Big(\frac{1}{T} \sum\limits_{t=0}^{T-1}\sum\limits_{s}\rho_t^*(s) \sum\limits_a \pi_t^*(a|s) A_{t,s,a}^{(k)} \Big) \notag\\
        & \overset{(b)}{=}  T \cdot  \frac{\lambda}{\nu} \cdot f\Big( \frac{1}{T} \left(J^*-J^{(k)}\right)\Big), \label{ieq:difference_1}
    \end{align}
    where $(a)$ follows from Jensen's inequality, the fact that $\max\limits_a A_{t,s,a}^{(k)} \ge \mathbb{E}_{a\sim\pi_t^*}[A_{t,s,a}^{(k)}]$ and the monotonicity of $f(x)$ for $x \ge 0$, and $(b)$ follows from the performance difference formula in \eqref{eq:perf_diff}. Expanding and rearranging $f(x)$ in the last equality directly yields Equation~\eqref{equ:ppg_improve}.

    We define the optimality gap as $\delta_k^*:=J^* - J^{(k)}\ge 0$ and  
    $\omega:=\lambda /\nu>0$. 
    From \eqref{ieq:difference_1}, we have
    \[J^{(k+1)}-J^{(k)}\ge \omega\frac{(\delta_k^*)^2}{\delta_k^*+C_1(\alpha)} .
    \]
    Equivalently,
    \begin{equation}
    \delta_{k+1}^* \le \delta_k^* -
    \omega\frac{(\delta_k^*)^2}{\delta_k^*+C_1(\alpha)} . \label{eq:pf_1}
    \end{equation}
    Therefore, $\{\delta_k^*\}_{k\ge0}$ is nonincreasing and bounded below by $0$, so it converges to some $\bar\delta\ge0$. Taking limits on
both sides of \eqref{eq:pf_1} yields
\[
\bar\delta\le\bar\delta-\omega\frac{\bar\delta^2}{\bar\delta+C_1(\alpha)}.
\]
Hence, we have
$
\omega\frac{\bar\delta^2}{\bar\delta+C_1(\alpha)}\le 0.
$
Since \(\omega>0\), \(C_1(\alpha)>0\), and \(\bar\delta\ge0\), this implies \(\bar\delta=0\). Consequently,
$
\lim\limits_{k\to\infty}J^{(k)}=J^*.
$
This completes the proof that the performance values converge monotonically to the global optimum.
\end{proof}

\section{Proof of Lemma~\ref{lemma:opt_condition-2}}
\label{app_proof_opt_condition_2}
The proof of Lemma~\ref{lemma:opt_condition-2} builds on the auxiliary Lemma~\ref{lemma:opt_condition}, which extends Lemma~19 in \cite{liu2025convergence} to the finite-horizon setting. As the derivation of Lemma~\ref{lemma:opt_condition} closely follows from the arguments in \cite{liu2025convergence} and relies only on the structural properties of PPG, we omit it for brevity.

\begin{lemma}
\label{lemma:opt_condition}
    For each stage $t$ with suboptimal actions, we define  $\epsilon_{t,s,a}^\pi:=\alpha_{t,s}^\pi(A_{t,s,a}^\pi - A_{t,s,a}^{\pi^*})$, $\epsilon_{t,s}^\pi:=[\epsilon_{t,s,a}^\pi]_{a\in \mathcal{A}_s}$, $\bar{\mathcal S}_t:=\left\{s\in\mathcal S_t:
\mathcal A_{t,s}^*\subsetneq\mathcal A_s \right\}$, where $\mathcal{A}_{t,s}^*$ denotes the set of optimal actions at stage $t$ and state $s$. 
    If the input policy $\pi$ satisfies  
    \begin{equation*}
        b_{t,s}^\pi+ \|\epsilon_{t,s}^\pi \|_\infty \le \frac{\alpha_{t,s}^\pi\Delta_t}{2}, \quad \forall t\in\mathcal{T}, s\in \bar{\mathcal S}_t,
    \end{equation*}
    where $\Delta_t=\min\limits_{s\in \bar{\mathcal S}_t,a\notin\mathcal{A}_{t,s}^*}\big| A_{t,s,a}^*\big|$, $b_{t,s}^\pi=\sum\limits_{a\in \mathcal{A}_s \backslash  \mathcal{A}_{t,s}^*} \pi_{t}(a|s)$, then the updated policy $\pi'$ obtained by PPG is guaranteed to be optimal.
\end{lemma}

\begin{proof}
    We restate Lemma~\ref{lemma:opt_condition} in terms of the value function. 
    With the performance difference formula in (\ref{eq:perf_diff}), for any  stage $t$ and distribution $\rho$ over $\mathcal{S}_t$, we have 
    \begin{align*}
        \mathbb{E}_{s\sim\rho}\left[V_t^*(s)\right]-\mathbb{E}_{s\sim\rho}\left[V_t^\pi(s)\right] &=\sum\limits_{\tau=t}^{T-1}\sum\limits_s \rho_\tau^\pi(s)\sum\limits_a \pi_\tau(a|s)[-A_\tau^*(s,a)]  \\
        & = \sum\limits_{\tau=t}^{T-1}\sum\limits_s \rho_\tau^\pi(s)\sum\limits_{a\notin \mathcal{A}_{\tau,s}^*} \pi_\tau(a|s)|A_\tau^*(s,a)|\\
        &\ge \sum\limits_{\tau=t}^{T-1}\sum\limits_s \rho_\tau^\pi(s)\sum\limits_{a\notin \mathcal{A}_{\tau,s}^*} \pi_\tau(a|s) \Delta_\tau \\
        &\ge \Delta\mathbb{E}_{s\sim\rho}[b_{t,s}^\pi] \quad (\Delta=\min\limits_t \Delta_t),
    \end{align*}
    where $\rho_t^\pi=\rho$ and for $\tau>t$, $\rho_\tau^\pi$ denotes the state-visitation distribution at stage $\tau$ induced by $\rho$ and $\pi$ from stage $t$ onward.
    Since the inequality holds for any distribution $\rho$, it follows that
    \begin{equation}
        b_{t,s}^\pi\le\frac{V_t^*(s)-V_t^\pi(s)}{\Delta}\le \frac{\|V_t^*-V_t^\pi\|_\infty}{\Delta}.
        \label{eq:b_bound}
    \end{equation}

    Next, to apply Lemma~\ref{lemma:opt_condition}, we need to bound the term $\|\epsilon_{t,s}^\pi \|_\infty=\alpha^\pi_{t,s}\|A_{t}^\pi(s,\cdot)-A^*_{t}(s,\cdot) \|_\infty$ in terms of $\|V_t^*-V_t^\pi\|_\infty$. For the difference between advantage functions, we have
    \begin{align}
        A_{t}^\pi(s,a)-A_{t}^*(s,a)&=[V_{t}^*(s)-V_t^\pi(s)]-[Q_t^*(s,a)-Q_t^\pi(s,a)] \notag \\
        &\le V_{t}^*(s)-V_t^\pi(s) \le \|V_{t}^*-V_t^\pi\|_\infty.
        \label{eq:difference_A1}
    \end{align}
    
    Subsequently, we derive an upper bound on $A_{t}^*(s,a) - A_{t}^\pi(s,a)$.     For the value function difference between the optimal policy $\pi^*$ and an arbitrary policy $\pi$ at stage $t$ and state $s$, we have
            \begin{align}
            V_t^*(s)-V_t^\pi(s)&=\sum\limits_{a\in \mathcal{A}_s} \left[\pi_t^*(a|s)-\pi_t(a|s) \right]r_t(s,a) + \sum\limits_{s'\in \mathcal{S}_{t+1}}\left[P_t^*(s'|s)V^*_{t+1}(s')- P_t^\pi(s'|s)V^\pi_{t+1}(s')\right] \notag\\
            &= \sum\limits_{a\in \mathcal{A}_s} \left[\pi_t^*(a|s)-\pi_t(a|s) \right] r_t(s,a) + \sum\limits_{s'\in \mathcal{S}_{t+1}}\left[P_t^*(s'|s)-P_t^\pi(s'|s)\right]V^*_{t+1}(s') \notag \\
            & \quad + \sum\limits_{s'\in \mathcal{S}_{t+1}} P_t^\pi(s'|s) \left[ V^*_{t+1}(s')- V^\pi_{t+1}(s')\right] \notag \\
            & \ge \sum\limits_{s'\in \mathcal{S}_{t+1}} P_t^\pi(s'|s) \left[ V^*_{t+1}(s')- V^\pi_{t+1}(s')\right], \notag
        \end{align}
        where $P_t^\pi(s'|s)=\sum\limits_{a\in \mathcal{A}_s }\pi_t(a|s)P_t(s'|s,a)$, and the inequality follows from the optimality of $\pi^*$, i.e., 
        \begin{equation*}
        \sum\limits_{a\in \mathcal{A}_s} \left[\pi_t^*(a|s)-\pi_t(a|s) \right] r_t(s,a) + \sum\limits_{s'\in \mathcal{S}_{t+1}}\left[P_t^*(s'|s)-P_t^\pi(s'|s)\right]V^*_{t+1}(s')\ge0.
        \end{equation*}
        Taking expectation with respect to a possible state-visitation distribution $\rho_t$ over $\mathcal{S}_t$ corresponding to some policy, we obtain 
        \begin{equation}
            \mathbb{E}_{s\sim \rho_t}\left[ V_t^*(s)-V_t^\pi(s)\right] \ge \mathbb{E}_{s'\sim \rho_{t+1}} \left[ V^*_{t+1}(s')- V^\pi_{t+1}(s')\right],
            \label{eq:diff_V_ineq}
        \end{equation}
        where $\rho_{t+1}(s')=\sum\limits_{s}\rho_t(s)P_t^\pi(s'|s)$. 
        Consequently, for the advantage difference we have
    \begin{align}
        A_{t}^*(s,a)-A_{t}^\pi(s,a)&=[Q_t^*(s,a)-Q_t^\pi(s,a)] - [V_{t}^*(s)-V_t^\pi(s)]  \notag\\
        &\le Q_t^*(s,a)-Q_t^\pi(s,a)   \notag \\
        &\le \|V_{t+1}^*-V_{t+1}^\pi\|_\infty  \notag\\
        &\le \frac{\mathbb{E}_{s\sim\rho_{t+1}}\left[V_{t+1}^*(s)-V_{t+1}^\pi(s)\right]}{\lambda}  \notag\\
        & \le \frac{\mathbb{E}_{s\sim\rho_{t}}\left[ V_t^*(s)-V_t^\pi(s)\right]}{\lambda}   \notag\\
        & \le \frac{\|V_t^*-V_t^\pi\|_\infty}{\lambda},
        \label{eq:difference_A2}
    \end{align}
    Combining (\ref{eq:difference_A1}) and (\ref{eq:difference_A2}), we obtain
    \begin{equation}
        \|\epsilon_{t,s}^\pi \|_\infty\le\frac{\alpha_{t,s}^\pi}{\lambda}\|V_t^*-V_t^\pi \|_\infty.
        \label{eq:epsilon_bound}
    \end{equation}

    Combining inequalities~$(\ref{eq:b_bound})$ and $(\ref{eq:epsilon_bound})$, we obtain
    \begin{equation*}
        b_{t,s}^\pi+\|\epsilon_{t,s}^\pi \|_\infty\le \frac{\|V_t^*-V_t^\pi\|_\infty}{\Delta} + \frac{\alpha_{t,s}^\pi}{\lambda}\|V_t^*-V_t^\pi\|_\infty, \quad \forall t \in \mathcal{T}, s\in \mathcal{S}_t,
    \end{equation*}
    According to Lemma~\ref{lemma:opt_condition} and $\lambda\alpha \le\alpha_{t,s}^\pi\le\alpha  $,  if
    \begin{equation*}
        \frac{\|V_t^*-V_t^\pi\|_\infty}{\Delta} + \frac{\alpha}{\lambda}\|V_t^*-V_t^\pi\|_\infty \le \frac{\lambda\alpha\Delta}{2}, \quad \forall t \in \mathcal{T},
    \end{equation*}
    i.e., $ \|V_t^*-V_t^\pi\|_\infty \le \frac{\alpha\lambda^2\Delta^2}{2(\lambda+\alpha \Delta)}$ holds for every stage $t$, then the updated policy $\pi'$ is guaranteed to be optimal.
    
    Finally, for any stage $t$, from Inequality~(\ref{eq:diff_V_ineq}) we have
    \begin{equation*}
        \left\| V_{t}^*-V_{t}^\pi \right\|_\infty\le \frac{\mathbb{E}_{s\sim \rho_t^\pi} \left[V_{t}^*(s)-V_{t}^\pi(s)\right] }{\lambda} \le \frac{\mathbb{E}_{s\sim \rho_0} \left[ V_{0}^*(s)-V_{0}^\pi(s)\right] }{\lambda} \le \frac{ \left\|V_{0}^*-V_{0}^\pi \right\|_\infty }{\lambda}.
    \end{equation*}
    Therefore, the optimality condition reduces to  $ \left\|V_{0}^*-V_{0}^\pi \right\|_\infty\le \frac{\alpha\lambda^3\Delta^2}{2(\lambda+\alpha \Delta)}$.
\end{proof}

\section{Proof of Theorem~\ref{thm:linear_convergence}}
\label{app_proof_linear_convergence}
\begin{proof}
Fix an arbitrary iteration \(k\). If \(\pi^{(k+1)}\) is optimal, then $\delta_{k+1}^*=0 \leq q_\alpha\delta_k^*.$ Suppose instead that $\pi^{(k+1)}$ is not optimal. By the
contrapositive of Lemma~\ref{lemma:opt_condition-2}, it follows that
\[
\|V_0^*-V_0^{(k)}\|_\infty>\frac{\alpha\lambda^3\Delta^2}
{2(\lambda+\alpha\Delta)}.
\]
Since Assumption~\ref{assume:state_visiting} implies
\(\rho_0(s)\geq\lambda\), we have
\begin{align*}
\delta_k^*&=\mathbb E_{s\sim\rho_0}\left[V_0^*(s)-V_0^{(k)}(s)\right]\\
&\geq\lambda\|V_0^*-V_0^{(k)}\|_\infty\\
&>\frac{\alpha\lambda^4\Delta^2}{2(\lambda+\alpha\Delta)}
=C_2(\alpha).
\end{align*}
Because $g(x)=\frac{x}{x+C_1(\alpha)}$
is increasing on \([0,\infty)\), it follows that $g(\delta_k^*)>\frac{C_2(\alpha)}{C_2(\alpha)+C_1(\alpha)}.$
Using Equation~\eqref{equ:ppg_gap_bound}, we obtain
$\delta_{k+1}^*<q_\alpha\delta_k^*$, which further gives
$ \delta_k^*\leq q_\alpha^k\delta_0^*, k\geq0.$ 
\end{proof}

\section{Proof of Theorem~\ref{thm:finite_itr_PPG}}
\label{app_proof_finite_itr_PPG}
\begin{proof}

Using Theorem~\ref{thm:linear_convergence} and the definition of $\delta_k^*$, we have 
\begin{align*}
    \|V_0^*-V_0^{(k)} \|_\infty \le \frac{1}{\lambda}\delta_k^*  \le  \frac{1}{\lambda}q_\alpha^{k} \delta_0^*  \le \frac{T}{\lambda} q_\alpha^{k},
\end{align*}
where the last inequality follows from the boundedness of the reward function.

According to Lemma~\ref{lemma:opt_condition-2}, 
PPG attains the optimal policy once
   $
        \frac{T}{\lambda} q_\alpha^{k}  \le \frac{\alpha\lambda^3\Delta^2}{2(\lambda+\alpha\Delta)}.
   $
Solving for $k$ yields
  \begin{equation*}
      k\ge  \frac{\log (\alpha\lambda^4\Delta^2)-\log 2T(\lambda+\alpha\Delta)}{\log q_\alpha},
  \end{equation*}
  where $\frac{\alpha\lambda^4\Delta^2}{2T(\lambda+\alpha\Delta)}<\frac{\lambda^4\Delta}{2T}<1$ due to $\Delta\le T$ and $\lambda\le1$.
  
  The ceiling gives the number of iterations required for the current policy to satisfy Lemma~\ref{lemma:opt_condition-2}; one additional update produces an optimal policy. This completes the proof.
\end{proof}

\section{Proof of Lemma~\ref{lemma:opt_a_support}}
\label{app_proof_opt_a_support}
\begin{proof}
    For any state $s$ and action $a$, it follows that
    \begin{equation}
    \label{ieq:Q_bound}
        \left|Q_t^*(s,a)-Q_t^V(s,a)\right|=\left|\mathbb{E}_{s'\sim P_t(\cdot|s,a)}[V_{t+1}^*(s')-V(s')]  \right|\le \|V_{t+1}^*-V \|_\infty< \frac{\Delta}{2}.
    \end{equation}
    For a state $s$ with suboptimal actions, let $a^* \in \mathcal{A}_{t,s}^*$ be an optimal action and $a \notin \mathcal{A}_{t,s}^*$ be any suboptimal action, then
    \begin{equation*}
        Q_t^V(s,a^*)> Q_t^*(s,a^*)-\frac{\Delta}{2}\ge Q_t^*(s,a)+\frac{\Delta}{2}>Q_t^V(s,a),
    \end{equation*}
    where the first and third inequalities follow from~(\ref{ieq:Q_bound}). The second inequality follows from  $Q_t^*(s,a^*)=V_t^*(s)=Q_t^*(s,a)-A_t^*(s,a)\ge Q_t^*(s,a)+\Delta$. 
    Therefore, $Q_t^V(s,a^*) > Q_t^V(s,a)$ for all suboptimal actions $a$, 
    which implies that any maximizer of $Q_t^V(s,\cdot)$ must be optimal. 
\end{proof}
\section{Proof of Theorem~\ref{thm:itr_bound_pi}}
\label{app_proof_itr_bound_pi}
\begin{proof}
Suppose that Assumption~\ref{assume:state_visiting} holds and that $\Delta>0$.
Let $\delta_k^*:=J^*-J^{(k)}$. By the performance difference formula and the greedy
policy-improvement rule,
\begin{align*}
J^{(k+1)}-J^{(k)}
=\sum_{t\in\mathcal T}\sum_{s\in\mathcal S_t}
  \rho_t^{(k+1)}(s)\max_{a\in\mathcal A_s}     A_t^{(k)}(s,a)
&\ge \frac{\lambda}{\nu}
  \sum_{t\in\mathcal T}\sum_{s\in\mathcal S_t}
  \rho_t^*(s)\max_{a\in\mathcal A_s}     A_t^{(k)}(s,a)\\
&\ge \frac{\lambda}{\nu}
  \sum_{t\in\mathcal T}\sum_{s\in\mathcal S_t}
  \rho_t^*(s)\sum_{a\in\mathcal A_s}
  \pi_t^*(a\mid s)A_t^{(k)}(s,a)\\
&=\frac{\lambda}{\nu}\delta_k^*,
\end{align*}
where the first inequality follows from
$\rho_t^{(k+1)}(s)\ge\lambda$,
$\rho_t^*(s)\le\nu$, and $\max\limits_{a\in\mathcal A_s}     A_t^{(k)}(s,a)\ge0$.
Consequently,
\[
    \delta_{k+1}^*
    \le \left(1-\frac{\lambda}{\nu}\right)\delta_k^*.
\]
If $\lambda=\nu$, one PI update is sufficient to attain
optimality. We therefore consider $0<\lambda<\nu$ and
write $q:=1-\lambda/\nu\in(0,1)$. Then 
\[
\delta_k^*\le q^k\delta_0^*\le Tq^k,
\]
where the last inequality follows from
$0\le r_t(s,a)\le1$.

We next show that $\|V_t^*-V_t^{(k)}\|_\infty
    \le\frac{\Delta}{2},
     \forall t\in\mathcal T$, is sufficient for the next PI update to produce an
optimal policy. Since $V_{t+1}^{(k)}\le V_{t+1}^*$,
define $\widetilde V_{t+1}
    :=V_{t+1}^{(k)}+\frac{\Delta}{4}\mathbf 1.$
The above condition, together with
$V_T^{(k)}=V_T^*=0$, implies
\[
    \|V_{t+1}^*-\widetilde V_{t+1}\|_\infty
    \le\frac{\Delta}{4}<\frac{\Delta}{2},
    \qquad \forall t\in\mathcal T.
\]
Moreover, because the transition probabilities sum to one, $Q_t^{\widetilde V_{t+1}}(s,a)
    =Q_t^{(k)}(s,a)+\frac{\Delta}{4}.$
Hence, by Lemma~\ref{lemma:opt_a_support}, $
    \operatorname*{arg\,max}_{a\in\mathcal A_s}
    Q_t^{(k)}(s,a)
    =
    \operatorname*{arg\,max}_{a\in\mathcal A_s}
    Q_t^{\widetilde V_{t+1}}(s,a)
    \subseteq\mathcal A_{t,s}^*.
$
Thus, the next PI policy selects only optimal actions
at every stage and state and is therefore optimal.

By Assumption~\ref{assume:state_visiting} and the value-gap propagation inequality
in Appendix~\ref{app_proof_opt_condition_2}, for every $t\in\mathcal T$,
\[
    \|V_t^*-V_t^{(k)}\|_\infty
    \le
    \frac{\mathbb E_{s\sim\rho_t^{(k)}}
    [V_t^*(s)-V_t^{(k)}(s)]}{\lambda}
    \le\frac{\delta_k^*}{\lambda}
    \le\frac{Tq^k}{\lambda}.
\]
Therefore, the next PI update is guaranteed to be
optimal whenever
$q^k\le\frac{\lambda\Delta}{2T}.$
Since $\log q<0$, this condition is equivalent to
\[
    k\ge
    \frac{\log(\lambda\Delta/(2T))}{\log q}.
\]
Taking the ceiling gives the number of updates sufficient
for the current policy to satisfy the above value-gap
condition. One additional greedy update produces an
optimal policy. Combining this bound with the
horizon-based bound in Theorem~\ref{thm:PI_convergence} yields
\[
    k_0=
    \min\left\{
    \left\lceil
    \frac{\log(\lambda\Delta/(2T))}
         {\log(1-\lambda/\nu)}
    \right\rceil+1,\ T
    \right\}.
\]
\end{proof}

\end{document}